\documentclass[smallextended,envcountsame]{svjour3}

\spnewtheorem{assumption}[theorem]{Assumption}{\bfseries}{\itshape}
\usepackage{amsmath,amssymb,mathtools}
\usepackage{graphicx,booktabs}
\usepackage{enumitem}
\usepackage{xcolor}
\usepackage{xurl}
\usepackage[colorlinks=true,linkcolor=blue,citecolor=blue,urlcolor=blue]{hyperref}
\newcommand{\dom}{\operatorname{dom}}
\smartqed
\setlist{topsep=2pt,itemsep=1pt,parsep=0pt}

\newcommand{\R}{\mathbb{R}}
\newcommand{\N}{\mathbb{N}}
\newcommand{\E}{\mathbb{E}}
\renewcommand{\P}{\mathbb{P}}
\newcommand{\dd}{\,\mathrm{d}}
\newcommand{\cL}{\mathcal{L}}
\newcommand{\hs}{h^\star}
\newcommand{\ba}{\mathbf{a}}\newcommand{\bb}{\mathbf{b}}\newcommand{\bg}{\mathbf{g}}
\newcommand{\cE}{\mathcal{E}}
\newcommand{\cG}{\mathcal{G}}
\newcommand{\cH}{\mathcal{H}}
\newcommand{\Cc}{C_c^\infty(\R^d)}
\newcommand{\Ltwo}{L^2(\pi)}
\newcommand{\Hone}{H^1(\pi)}
\DeclareMathOperator{\dvg}{div}

\mathtoolsset{showonlyrefs}

\title{A rational sum-of-squares hierarchy for large
deviations and importance sampling
\thanks{No part of this manuscript has been published or
submitted elsewhere, apart from its arXiv preprint,
and no part will be submitted elsewhere for publication
while this manuscript is under review.}}
\titlerunning{A rational SOS hierarchy for large deviations and importance sampling}
\author{Saroj Prasad Chhatoi \and Gabriele Steidl}

\institute{
  Saroj Prasad Chhatoi \and Gabriele Steidl
  \at
  Institut f\"ur Mathematik,
  Technische Universit\"at Berlin, Berlin, Germany\\
\email{chhatoi@math.tu-berlin.de} (corresponding author)\\ \email{steidl@math.tu-berlin.de}
}

\date{}

\begin{document}
\maketitle
\begin{abstract}
Rare fluctuations of time averages in ergodic diffusions are governed by the scaled cumulant generating function (SCGF), whose Legendre transform gives the large-deviation rate function. In metastable systems, simulations may miss the rare trajectories determining the SCGF. For reversible overdamped Langevin dynamics on $\R^d$ with a polynomial potential and a polynomial observable of suitable degree, the Rayleigh--Ritz principle for the tilted generator yields a semi-infinite linear program for the SCGF. Using a null-Lagrangian identity, we reformulate this problem as a convex minimization over vector fields. The objective is the supremum of an explicit pointwise function of the field and its divergence. A field together with a uniform upper bound on this function constitutes a certificate for an upper bound on the SCGF. The minimum is attained by the scaled logarithmic gradient of the principal eigenfunction of the tilted generator. Polynomial certificate fields obey an intrinsic degree cap and are in general not exact. Using rational fields and Reznick's uniform denominators, we construct a sum-of-squares hierarchy of semidefinite programs on the noncompact domain $\R^d$ whose optimal values decrease to the SCGF. Each admissible gradient certificate field also defines an importance-sampling drift for the exponential moments underlying the SCGF. We show that the exponential growth rate of the relative second moment of the resulting unbiased estimator is at most twice the gap of the certified bound. Numerical experiments illustrate the method. In one- and two-dimensional examples, exact rational arithmetic yields rigorous bounds on the SCGF and the asymptotic efficiency of the samplers.


\end{abstract}

\section{Introduction}

Rare events such as heat waves, failures of engineered systems, or transitions between metastable molecular states occur with small probability but dominate risk or set the relevant time scales \cite{Bucklew,Touchette}. Many concern quantities accumulated over time, such as the mean temperature over a season \cite{RagoneWoutersBouchet}, the work or heat exchanged in an experiment, or the throughput of a queue, and are thus rare fluctuations of time averages. For ergodic diffusions, their probability decays exponentially in the length of the time window, at a rate given by the rate function of a large deviation principle \cite{DemboZeitouni,Touchette}. This rate function is the Legendre transform of the scaled cumulant generating function (SCGF), which is therefore the central quantity to compute \cite{ChetriteTouchette,Touchette}.

Except in special cases, neither quantity is available in closed form. Lower bounds on the SCGF, i.e., upper bounds on the rate function, follow from auxiliary dynamics. By Jensen's inequality on path space, every modified drift yields one \cite{ChetriteTouchetteVariational,DechantSasa}. This underlies the thermodynamic uncertainty relations \cite{GingrichEtAl,PietzonkaBaratoSeifert} and simulation-based variational estimates \cite{JacobsonWhitelam}. Bounds in the opposite direction, i.e., lower bounds on the rate function, follow from functional inequalities of Poincar\'e or transport-information type \cite{GuillinLeonardWuYao,Lezaud}. They are explicit, but depend on the observable only through a few quantities such as its variance or oscillation and are not sharp in general. Our certificates provide lower bounds on the rate function that converge to the exact value.

The SCGF only describes the asymptotic exponential rate, whereas finite-time quantities such as exponential moments or probabilities of
atypical time averages, as well as the rare trajectories themselves, have to
be estimated by simulation. For these quantities, the relative variance of
direct Monte Carlo grows exponentially with the time window, since they are
dominated by trajectories that the dynamics rarely produces. Metastability
aggravates this. If the dominant trajectories lie behind an energy barrier,
even reaching them takes a time exponential in the barrier height. Population
methods such as cloning \cite{GKP,LecomteTailleur} and splitting
\cite{CerouGuyader} propagate many copies of the dynamics and select them by
their weights, and spectral discretizations of the tilted generator are
accurate but limited to low dimensions. Monte Carlo and population methods
explore the state space by simulating the dynamics, so they must first
discover a region behind a barrier, and before this happens they converge,
with small error bars, to a wrong value (Section~\ref{sec:numerics}).

Importance sampling can in principle avoid this, since it simulates a
controlled dynamics with a modified drift, which can drive the process across
the barrier towards the rare region, and corrects for the change of measure
by the likelihood ratio \cite{Bucklew,DupuisWang,HartmannSchuetteWeberZhang}. The ideal importance-sampling measure is the classical zero-variance change
of measure \cite{Bucklew}. For diffusion processes, such changes of measure
can be realized through controlled drifts and are closely connected to
stochastic optimal control and dynamic importance sampling \cite{DupuisWang}.
In practice, only approximate controls are available, and the efficiency of
the resulting estimator is difficult to assess. Non-asymptotic bounds on the
relative error in terms of the deviation from the optimal control have been
derived in \cite{HartmannRichter}, but since the optimal control is unknown,
these bounds cannot be evaluated a priori. In the large deviation regime,
efficiency is measured by the exponential growth rate of the second moment of
the estimator, and asymptotically efficient schemes can be constructed from
subsolutions of the associated Hamilton--Jacobi--Bellman
equation \cite{DupuisWang}. Under metastability, however, such schemes can degrade near rest points in hitting-time problems and perform poorly even when they are asymptotically optimal \cite{DupuisSpiliopoulosZhou}, and finding good
controls requires additional strategies \cite{RiberaBorrellQuerRichterSchuette}.
Path-space importance weights of this kind are also central in recent learning-based samplers, for instance to learn the Doob $h$-transform of a
tilted path measure \cite{DenkerPadhyVargasHertrich}, to correct neural
transport schemes for multimodal targets by importance-based
resampling \cite{HertrichGruhlke}, and in stochastic normalizing flows that
combine learned transformations with Langevin and Metropolis--Hastings
steps \cite{HagemannHertrichSteidl}. Apart from subsolution-based
constructions, the quality of a given control is assessed empirically, and no
bound on its efficiency is available before simulation.

In this paper, we provide computable certificates for both tasks, bounding
the SCGF and importance sampling. For
reversible Langevin dynamics with polynomial potential and an observable, a
single vector field provides an upper bound on the SCGF, and hence a lower
bound on the rate function, and defines an importance-sampling drift whose
asymptotic efficiency is controlled by this bound. The starting point is an exact characterization of the SCGF as the minimum
over vector fields of a pointwise bound. It is related to classical characterizations of the principal eigenvalue
\cite{Hersch1961,DonskerVaradhanPNAS}, and its minimizer determines the drift of the dynamics conditioned on the rare event~\cite{ChetriteTouchette}. 

Since this bound rests on a pointwise inequality on the whole state space,
it is amenable to sum-of-squares (SOS) optimization, in which the condition
that a polynomial is a sum of squares is a semidefinite constraint on its
coefficients~\cite{Lasserre2001,Parrilo2003}. For stochastic differential equations, SOS bounds have been obtained for stationary averages on $\R^d$~\cite{FantuzziGoluskinHuangChernyshenko2016},
without convergence guarantees in general, and convergent SOS hierarchies on bounded domains have been developed for functionals of stochastic differential equations~\cite{HenrionJuncaVelasco2024} and, closest
to our approach, for integral variational problems including principal eigenvalues, via the null-Lagrangian pointwise dual relaxation
of~\cite{ChernyavskyBramburgerFantuzziGoluskin2023}. Their convergence proofs rely on the compactness of the domain, which is not available for our principal eigenvalue on $\R^d$. We overcome this with rational fields and Reznick's uniform denominators, which places the problem within positivity certificates on noncompact sets ~\cite{Reznick,PutinarVasilescu,MaiLasserreMagron}, applied to a polynomial that depends quadratically on the unknown field. Unlike trajectory-based methods, which estimate the SCGF statistically from simulated paths, these certificates are obtained by convex optimization and hold globally, so no simulated trajectory needs to cross a metastable barrier to identify the region favoured by the tilt.

Our contributions are the following:
\begin{enumerate}
\item \emph{Pointwise variational principle.} Using a null-Lagrangian identity, we reformulate the Rayleigh--Ritz characterization of the SCGF as an exact, infinite-dimensional convex minimization over vector fields whose only constraint is a pointwise inequality on $\R^d$ 
(Section~\ref{sec:certificates} and
\eqref{eq:residual}).
\item \emph{Convergent rational SOS hierarchy.} We show that polynomial
certificate fields have degree at most $2m-1$, so increasing the degree
beyond this threshold cannot improve the polynomial bound. We construct
a hierarchy of semidefinite programs over rational fields whose optimal
values converge to the SCGF (Section~\ref{sec:SOS}).
\item \emph{A priori efficiency bounds for importance sampling.} For admissible
gradient fields, the growth rate of the relative second moment of the associated
estimator is at most twice the gap of the certified bound, which is computed
before any sampling (Section~\ref{sec:IS}).
\item \emph{Numerical evidence.} In metastable examples, the certificates
bracket the SCGF tightly, and the resulting samplers remain accurate where
cloning fails. In the one- and two-dimensional examples, the brackets and the efficiency bounds are verified in exact rational arithmetic. A twenty-dimensional separable benchmark is solved in under
0.1 seconds (Section~\ref{sec:numerics}).
\end{enumerate}
The paper is organized as follows.  Section~\ref{sec:setting} introduces the Langevin dynamics and the large deviation problem.  Section~\ref{sec:tilted} characterizes the SCGF as a principal eigenvalue of a tilted operator. Sections~\ref{sec:certificates} and~\ref{sec:SOS} contain the certificates, 
including a semidefinite hierarchy.
Importance sampling based on these certificates is addressed in Section \ref{sec:IS}. Finally, Section~\ref{sec:numerics} illustrates our approach by numerical experiments.

\section{Large deviation principle for Langevin dynamics
}\label{sec:setting}
In this section, we introduce the overdamped Langevin diffusion with a
polynomial potential, establish its well-posedness, and recall its
ergodicity under a growth condition on the potential. Then we  describe the large deviations of time averages through
the scaled cumulant generating function (SCGF) and the rate function given
by the G\"artner--Ellis theorem. The existence of the SCGF is established in
Section~\ref{sec:tilted}.

We consider the overdamped Langevin diffusion on $\R^d$,
\begin{equation}\label{eq:sde}
\dd X_t=-\nabla V(X_t)\dd t+\sqrt{2\varepsilon}\dd W_t,\qquad\varepsilon>0,
\end{equation}
where $(W_t)_{t\ge0}$ is a standard Brownian motion and $V\in\R[x]$, where $\R[x]$ denotes the ring of polynomials in $d$ variables. Throughout this paper, we impose the following condition.

\begin{assumption}\label{assume:potential}
The function $V\in\R[x]$ in \eqref{eq:sde} has even degree $2m$, $m\in\N$, and there exist $c_1>0$ and $c_2\in\R$ such that
\begin{equation}\label{eq:V_coercive}
V(x)\ge c_1|x|^{2m}-c_2\qquad\text{for all }x\in\R^d .
\end{equation}
\end{assumption}
We denote by $V_{2m}$ the leading homogeneous part of $V$, which is positive definite by~\eqref{eq:V_coercive}.

Since the drift $-\nabla V$ is locally Lipschitz, local SDE theory yields a unique maximal strong solution, see \cite[Section~3.4]{Khasminskii}. The following proposition rules out explosion in finite time, so that this solution is global. The proof is given in Appendix \ref{appa}.

\begin{proposition}\label{prop:global_solvability}
Let Assumption~\ref{assume:potential} be fulfilled. Then, for every $x\in\R^d$, the Langevin equation \eqref{eq:sde} with $X_0=x$ admits a unique global strong solution.
\end{proposition}

Proposition \ref{prop:global_solvability} remains true for random initial conditions $X_0$  independent of $W_t$, $t\ge 0$, but we only need deterministic initial conditions.
We work on the canonical path space $\Omega\coloneqq C([0,\infty);\R^d)$ with its Borel $\sigma$-algebra, the coordinate process $X_t(\omega)\coloneqq\omega(t)$, $\omega \in \Omega$ and   the canonical filtration $(\mathcal F_t)_{t\ge0}$, $\mathcal F_t:=\sigma(X_s:\,s\le t)$.  By $\P_x$ we denote the law of the solution of \eqref{eq:sde} starting in  $X_0=x$. For notational convenience, we write $\E_x$ for the expectation under $\P_x$, often also denoted by $\E[\,\cdot\,|\,X_0=x]$.  The process $(X_{t})_{t\ge 0}$ is Markov with respect to $(\mathcal F_t)_{t \ge 0}$, and its transition semigroup $(P_{t})_{t\ge 0}$ acts on $g\in C_{b}(\mathbb{R}^{d})$ by
\(
  P_{t}g(x):=\mathbb{E}_{x}\!\big[g(X_{t})\big],
  \; t\ge 0,\ x\in\mathbb{R}^{d}.
\)
Under Assumption~\ref{assume:potential}, the diffusion \eqref{eq:sde} has a unique invariant probability measure, that is, a unique probability measure $\pi$ on $\R^d$ with $\int_{\R^d}P_t g\dd\pi=\int_{\R^d} g\dd\pi\ \text{for all } g\in C_b(\R^d) \text{ and all } t\ge0.$
 It is given by the Gibbs measure
\begin{equation}\label{eq:invariant_measure}
\dd\pi(x)=\rho(x)\dd x,\qquad\rho(x)\coloneqq Z^{-1}e^{-V(x)/\varepsilon},\qquad Z\coloneqq\int_{\R^d}e^{-V(x)/\varepsilon}\dd x,
\end{equation}
see \cite[Proposition~4.2]{Pavliotis}. This measure is well defined, since we have by \eqref{eq:V_coercive} that
\(
e^{-V(x)/\varepsilon}\le e^{c_2/\varepsilon}e^{-c_1|x|^{2m}/\varepsilon},\; x\in\R^d,
\)
so that $Z\in(0,\infty)$, and $\pi$ is a probability measure on $\R^d$ with finite moments of all orders.

A Markov process $(X_t)_t$  is called \emph{ergodic} with invariant measure $\pi$, if $\pi$ is its unique invariant probability measure and, for every $x\in\R^d$ and every $f\in L^1(\pi)$,
\[
\lim_{T\to\infty}\frac1T\int_0^Tf(X_t)\dd t= \bar f \coloneqq \int_{\R^d}f\dd\pi\qquad\P_x\text{-almost surely}.
\]
By  \cite[Proposition~4.2]{Pavliotis}, we have the following result.

\begin{proposition}\label{prop:ergodicity}
Let Assumption~\ref{assume:potential} be fulfilled. Then the diffusion \eqref{eq:sde} is ergodic with invariant measure $\pi$ given by \eqref{eq:invariant_measure}.
\end{proposition}

For some fixed, nonconstant $f\in\R[x]$, 
consider the \emph{time average}
\begin{equation}\label{eq:time-average}
A_T\coloneqq\frac1T\int_0^T f(X_t)\dd t,\qquad T>0 .
\end{equation}
Since the paths $t\mapsto X_t(\omega)$ are continuous, $A_T\colon\Omega\to\R$ is well defined and measurable, that is, a random variable on $\Omega$. Since $\pi$ has finite moments of all orders, we have $f \in L^1(\pi)$, and Proposition~\ref{prop:ergodicity} gives
\begin{equation} \label{eq:typical}
\P_x\Big(\Big\{\omega\in\Omega:\ \lim_{T\to\infty}
A_T(\omega)
=\bar f\Big\}\Big)=1,
\end{equation}
that is, $A_T\to \bar f$ $\P_x$-almost surely as $T\to\infty$. 
By the \emph{large deviation principle} \cite{DemboZeitouni,Touchette}, fluctuations away from $\bar f$ can be described 
informally\footnote{The precise version of what “$A_T\approx\xi$” really stands for is 
$$-\inf_{\xi\in B^\circ} I(\xi) \le \liminf_{T\to\infty}\frac1T\log \mathbb P_x(A_T\in B) \le \limsup_{T\to\infty}\frac1T\log \mathbb P_x(A_T\in B) \le -\inf_{\xi\in \bar B} I(\xi),$$
for all Borel measurable sets $B$.} as
\begin{equation} \label{eq:ldp}
\P_x(A_T\approx\xi)\asymp\exp\big(-TI(\xi)\big)
\end{equation}
with a so-called  \emph{rate function} $I$.
Here 
$\asymp$ denotes logarithmic equivalence as $T\to\infty$ meaning that 
$
\lim_{T\to\infty}\frac{1}{T}\log \mathbb P_x(A_T\approx\xi) = -I(\xi).
$
In particular, we have $I(\bar f) = 0$.
To characterize $I$, we introduce the exponential moment
\begin{equation}\label{eq:z}
 z_T(x):=\E_x[\exp(kTA_T)],\qquad k\in\R,
\end{equation}
and the \emph{scaled cumulant generating function} (SCGF)
\begin{equation}\label{eq:scgf}
\Lambda(k)\coloneqq
\lim_{T\to\infty}
\frac1T\log z_T(x),\qquad k\in\R,
\end{equation}
whenever this limit exists. Clearly, we have $\Lambda(0) = 0$. 
If the above limit exists for every $k \in \R$ and $\Lambda$ is differentiable on $\R$, 
the G\"artner--Ellis theorem \cite[Thm.~2.3.6]{DemboZeitouni} yields the large deviation principle with the   \emph{convex rate function}
\begin{equation}\label{eq:legendre}
I(\xi)=\sup_{k\in\R}\big\{k\xi-\Lambda(k)\big\},\qquad\xi\in\R .
\end{equation}
Note that by definition $I(\xi) \ge -\Lambda(0) = 0$.

We will see in Theorem~\ref{thm:spectral} that for the diffusion
\eqref{eq:sde} satisfying Assumption~\ref{assume:potential} and
$f\in\R[x]$ with sufficiently small degree, the limit in \eqref{eq:scgf}
exists and $\Lambda$ is real-analytic on $\R$. As a limit of convex
functions, $\Lambda$ is also convex, so the Legendre transform
\eqref{eq:legendre} can be inverted,
\begin{equation}\label{eq:varadhan}
  \Lambda(k) = \sup_{\xi\in\R} \bigl\{ k\xi - I(\xi) \bigr\},
  \qquad k\in\R,
\end{equation}
which is also the content of Varadhan's lemma
\cite[Thm.~4.3.1]{DemboZeitouni}. By convex duality, the supremum is
attained exactly at $\xi_k\coloneqq\Lambda'(k)$. Thus $\xi_k$ is the value
of the time average $A_T$ around which the paths that dominate
$z_T(x)$ concentrate.


\section{Tilted generator and eigenvalue optimization problem }\label{sec:tilted}
In this section, we will see that the exponential moment $z_T(x)$ grows exponentially at the rate $\Lambda(k) = -\lambda_0(k)$, where $\lambda_0(k)$ is the principal (smallest) eigenvalue of a self-adjoint tilted generator $-\cL_k$ on $L^2(\pi)$. This identifies the SCGF $\Lambda$ with a spectral quantity, and via the corresponding Rayleigh–Ritz characterization its computation becomes an eigenvalue optimization problem.

The generator of the transition semigroup $(P_t)_{t\ge 0}$ is given by
\begin{equation} \label{trans_semigroup}
\cL g(x)\coloneqq\lim_{t\downarrow0}\frac{P_tg(x)-g(x)}{t}=\lim_{t\downarrow0}\frac{\E_x\big[g(X_t)]- g(x)}{t},
\end{equation}
for all $g\in C_b(\R^d)$ and $x\in\R^d$ for which the limit exists \cite{Oksendal}.  
For $g\in \Cc$, It\^o's formula shows that the above limit exists and is given by the differential operator
\(
\cL g=-\nabla V\cdot\nabla g+\varepsilon\Delta g ,
\)
which acts more generally on $C^2(\R^d)$. In divergence form with  the stationary density $\rho$ in \eqref{eq:invariant_measure} 
it becomes
\begin{equation}\label{eq:divform}
  \cL g = \varepsilon\,\rho^{-1}\operatorname{div}\!\big(\rho\,\nabla g\big).
\end{equation}
For $g,h\in C_{c}^{\infty}(\mathbb{R}^{d})$, the field $\rho\,g\,\nabla h$ has
compact support, so the divergence theorem applied to \eqref{eq:divform} gives
the integration-by-parts identity
\begin{equation}\label{eq:ibp}
  \langle g,-\cL h\rangle_{L^{2}(\pi)}
  = \varepsilon\int_{\mathbb{R}^{d}}\nabla g\cdot\nabla h\dd \pi .
\end{equation}
Hence $-\cL$ is symmetric and nonnegative on
$C_{c}^{\infty}(\mathbb{R}^{d})\subset L^{2}(\pi)$.
By Jensen's inequality and the invariance of $\pi$ we have
\[
\|P_tg\|_{L^2(\pi)}^2
\le
\int_{\R^d}P_t(|g|^2)\dd\pi
=
\|g\|_{L^2(\pi)}^2.
\]
Hence each $P_t$ extends uniquely to a contraction $\bar P_t$ on $L^2(\pi)$ \cite[Sec.~2.6]{Pavliotis}. Moreover, the extended semigroup is strongly continuous: indeed, for every $g\in C_c^\infty(\R^d)$, continuity of the sample paths implies $P_tg(x)\to g(x)$ as $t\downarrow0$, and dominated convergence gives
$
\|P_tg-g\|_{L^2(\pi)}\to 0.
$
Strong continuity for general $g\in L^2(\pi)$ then follows from the density of $C_c^\infty(\R^d)$ in $L^2(\pi)$ and contractivity.
Hence, there is a unique closed, densely-defined operator $\cL$ on $L^2(\pi)$, i.e. its domain $\dom(\cL)$ is dense in $L^2(\pi)$,
that generates the extended semigroup $(\bar P_t)$. Further,  it agrees with the differential operator $-\nabla V\cdot\nabla + \varepsilon\Delta$ on the core $C_c^\infty(\R^d)$.

In the expectation in \eqref{eq:z}, each trajectory $(X_s)_{0 \le s\le T}$ is weighted: for $k>0$, trajectories along which $A_T$ is large receive more weight, and for $k<0$ those along which it is small. To see how this weighted expectation evolves in time, fix an initial function
$g\in C_{c}^{\infty}(\mathbb{R}^{d})$ and set
\[
u(t,x)\coloneqq\E_x\Big[\exp\Big(k\int_0^tf(X_s)\dd s\Big)g(X_t)\Big],\ t\ge0,\ x\in\R^d.
\]
It\^o's formula applied to $\exp\big(k\int_0^tf(X_s)\dd s\big)g(X_t)$ shows that $u$ solves 
\begin{equation}\label{eq:feynman_kac_evolution}
\partial_tu=\cL_ku \quad \text{with } u(0,\cdot)=g,
\end{equation}
with the \emph{tilted generator}
\(
\cL_ku\coloneqq\cL u+kfu,\  u\in \Cc.
\)
This is the Feynman--Kac formula \cite[Section~3.4]{Pavliotis}, \cite{FerreRoussetStoltz}. 
The tilt adds the potential $kf$ to the generator, which makes the evolution grow or decay exponentially instead of conserving mass. 
In semigroup notation, 
\begin{equation} \label{evo}
u(t,\cdot)=P^k_tg,
\end{equation}
where $(P^k_t)_{t\ge0}$ is the Feynman--Kac semigroup generated by $\cL_k$. For $g=\mathbf 1$, we have $z_T(x)=P^k_T\mathbf 1(x)$, and the SCGF \eqref{eq:scgf} becomes
\[
\Lambda(k)=\lim_{T\to\infty}\frac1T\log P^k_T\mathbf 1(x).
\]
Computing $\Lambda(k)$ thus reduces to the long-time growth of the Feynman--Kac semigroup. 


Since $-\cL$ is symmetric on $C_c^\infty(\mathbb R^d)$, the same holds true for $-\cL_k$.
The associated quadratic form
\begin{equation}\label{eq:form}
\mathcal E_k[\varphi]\coloneqq
\langle\varphi,-\mathcal L_k\varphi\rangle_{L^2(\pi)}
=
\int_{\mathbb R^d}
\varepsilon|\nabla\varphi|^2-kf\varphi^2\dd\pi,
\qquad \varphi\in C_c^\infty(\mathbb R^d)
\end{equation}
may be unbounded from below, since $-kf$ could be unbounded. 
Fortunately, for $f \in \R[x]$ with a certain degree, we obtain boundedness by the next proposition,
that is,
$\cE_k[\varphi]\ge-c\|\varphi\|_{\Ltwo}^2$ for some $c\ge0$ and all
$\varphi\in \Cc$.
Recall, that then its \emph{form norm} is defined by
\[
\|\varphi\|_{\cE_k}\coloneqq\big(\cE_k[\varphi]+(c+1)\|\varphi\|_{\Ltwo}^2\big)^{1/2},
\qquad\varphi\in \Cc,
\]
and different choices of $c$ give equivalent norms.
The space $\Cc$ is not closed with respect to the form norm,
but by \cite[Ch.~VI, Thm.~1.27]{Kato} it is closable, i.e. has  a closed extension. Its
\emph{closure} $\bar\cE_k$ is the smallest closed extension, obtained by
completing $\Cc$ in the form norm. A subspace of $\dom(\bar\cE_k)$ is a
\emph{form core} if it is dense in $\dom(\bar\cE_k)$ with respect to $\|\cdot\|_{\bar\cE_k}$.

We introduce the ground-state transformation
\[
 \mathcal U\colon\Ltwo\to L^2(\R^d),\qquad
 \mathcal U\varphi\coloneqq\rho^{1/2}\varphi.
\]
The associated Schr\"odinger differential expression is
\begin{equation}\label{eq:schrodinger}
 \cH_k\coloneqq-\varepsilon\Delta+U_k,\qquad
 U_k\coloneqq\frac{|\nabla V|^2}{4\varepsilon}-\frac{\Delta V}{2}-kf.
\end{equation}

\begin{proposition}\label{lem4}
Suppose that Assumption~\ref{assume:potential} is fulfilled and that $f \in \R[x]$ with $\deg f\le 4m-3$. Then, for every $k\in\R$ the quadratic form $\cE_k$ in \eqref{eq:form} is bounded from below on $\Cc$ and thus closable. Its closure $\bar\cE_k$ has domain 
\[
\Hone\coloneqq
\big\{u\in\Ltwo:\ \nabla u\in L^2(\pi;\R^d)\big\},
\]
where $\nabla u$ denotes the weak gradient. 
Its form norm is equivalent to the norm 
\[
\|u\|_{\Hone}^2\coloneqq
\|u\|_{\Ltwo}^2+\|\nabla u\|_{L^2(\pi)}^2
\]
of $\Hone$, and $\Cc$ is a form core.
\end{proposition}

The proof is given in Appendix \ref{app:forms}.

By the first representation theorem
\cite[Ch.~VI, Thms.~2.1 and~2.6]{Kato}, the closed form $\bar\cE_k$  determines a unique self-adjoint operator, which we denote, by abuse of notation, by $-\mathcal L_k$ again with
$\dom(\mathcal L_k)\subset \dom(\bar\cE_k)$ and
$\bar\cE_k(\varphi,\psi)=\langle -\mathcal L_k \varphi,\psi\rangle_{\Ltwo}$ for
$\varphi\in \dom(\mathcal L_k)$ and $\psi\in \dom(\bar\cE_k)$, where $\bar\cE_k(\cdot,\cdot)$ is the
symmetric bilinear form obtained by polarization. Indeed $- \mathcal L_k$ is the Friedrichs extension of the symmetric operator
\cite[Ch.~VI, Sec.~2.3]{Kato}. Finally, we have \begin{equation}\label{eq:rayleigh-general}
\inf\sigma(- \mathcal L_k)=\inf_{0\neq\varphi\in \Cc}\frac{\bar\cE_k[\varphi]}{\|\varphi\|_{\Ltwo}^2}.
\end{equation}
The following theorem refines the spectral properties of $\mathcal L_k$.

\begin{theorem}\label{thm:spectral}
Suppose that Assumption~\ref{assume:potential} is fulfilled and that $f \in \R[x]$ with $\deg f\le 4m-3$. Then, for every $k \in \R$, the following holds true:
\begin{enumerate}
\item[{\rm (i)}] The self-adjoint operator $-\cL_k$ associated with $\bar\cE_k$ has a compact resolvent. Its spectrum consists of eigenvalues
$\lambda_0(k)<\lambda_1(k)\le\lambda_2(k)\le\cdots\to+\infty$ of finite multiplicity, and
\begin{equation}\label{eq:minmax}
\lambda_0(k)=\inf_{0\ne\varphi\in\Cc}\frac{\cE_k[\varphi]}{\|\varphi\|_{\Ltwo}^2}.
\end{equation}
The eigenvalue $\lambda_0(k)$ is simple, and its eigenspace is spanned by a function $\hs_k\in C^\infty(\R^d)$ with $\hs_k>0$ on $\R^d$ and $\|\hs_k\|_{\Ltwo}=1$. 
\item[{\rm (ii)}] The limit \eqref{eq:scgf} exists for every $x\in\R^d$, does not depend on $x$, and
\begin{equation}\label{eq:scgf-eigen}
\Lambda(k)=-\lambda_0(k).
\end{equation}
\item[{\rm (iii)}] The map $k\mapsto\Lambda(k)$ is real-analytic on $\R$. In particular, \eqref{eq:legendre} holds true.
\end{enumerate}
\end{theorem}

The proof is given in Appendix \ref{app:forms}.
Next, we illustrate the theorem with an example. 

\begin{example}[Ornstein--Uhlenbeck process]\label{ex:OU}
Let $d=1$, $V(x)=\frac12x^2$ and $f(x)=x$ so that $m=1$, and $\deg f=1=4m-3$. 
(i) The diffusion \eqref{eq:sde} is the Ornstein--Uhlenbeck process having  the centered Gaussian  with variance $\varepsilon$ as invariant measure $\pi$ and
\(
\cL_ku=\varepsilon u''-xu'+kxu .
\)
The eigenvalues and eigenfunctions of $-\cL_k$ are
\[
\lambda_n(k)=n-\varepsilon k^2,\qquad
r_n(x)=\mathrm{H}_n\Big(\frac{x-2\varepsilon k}{\sqrt\varepsilon}\Big)e^{kx},\qquad n\in\N_0,
\]
where $\mathrm{H}_n$ denotes the $n$-th probabilist's Hermite polynomial ($\mathrm{H}_0 = 1$, $\mathrm{H}_1(x) = x, \ldots$). 
Consequently, every eigenvalue is simple, the spectral gap equals $1$ for every $k$, and $\cE_k[\varphi]\ge-\varepsilon k^2\|\varphi\|^2_{\Ltwo}$. The normalized principal eigenfunction is
\(
\hs_k(x)=e^{kx-\varepsilon k^2}>0 .
\)
(ii)  Since $\int_0^TX_t\dd t$ is Gaussian with mean $x(1-e^{-T})$ and variance $2\varepsilon\big(T-2(1-e^{-T})+\frac12(1-e^{-2T})\big)$, we obtain
\[
\log z_T(x)
=\varepsilon k^2T+kx(1-e^{-T})-\varepsilon k^2\big(2(1-e^{-T})-\tfrac12(1-e^{-2T})\big).
\]
Hence $\frac1T\log z_T(x)\to\varepsilon k^2=-\lambda_0(k)$ for every $x$, in agreement with \eqref{eq:scgf-eigen}. More precisely,
\[
e^{-\varepsilon k^2T}\,z_T(x)\;\longrightarrow\;e^{kx-\frac32\varepsilon k^2}=\hs_k(x)\,\langle 1,\hs_k\rangle_{\Ltwo},
\]
which is the leading term of the eigenfunction expansion in the proof of Theorem~\ref{thm:spectral}(ii). The correction is of order $e^{-T}=e^{-(\lambda_1-\lambda_0)T}$.
\\
(iii) The function $\Lambda(k)=\varepsilon k^2$ is analytic, and \eqref{eq:legendre} gives
\(
I(\xi)=\frac{\xi^2}{4\varepsilon}
\)
with minimum at $\Lambda'(0)=0=\bar f$ and $I''(0)=1/\Lambda''(0)$, where $\Lambda''(0)=2\varepsilon$ is the asymptotic variance of $\sqrt T A_T$. 
\hfill $\diamond$
\end{example}

Except for special cases such as in Example~\ref{ex:OU}, the SCGF and the rate function are not available in closed form. Numerical methods, such as spectral discretizations of $\cL_k$ or population-dynamics algorithms \cite{GKP,LecomteTailleur}, provide approximations, but without guarantees. In the next sections, we compute certified bounds on $\Lambda(k)$, and hence on $I$, by convex optimization.


\section{Null-Lagrangian certificates}\label{sec:certificates}
By Theorem~\ref{thm:spectral}, the SCGF is the supremum of a Rayleigh quotient over test functions,
\begin{equation}\label{eq:rayleigh-scgf}
\Lambda(k)=\sup_{0\neq\varphi\in\Cc}\frac{-\cE_k[\varphi]}{\|\varphi\|^2_{\Ltwo}} .
\end{equation}
As a function of $\varphi$, the Rayleigh quotient is not concave, so that \eqref{eq:rayleigh-scgf} is not a convex optimization problem, and every trial function only yields a lower bound on $\Lambda(k)$. Upper bounds come
from the equivalent epigraph formulation
\begin{equation}\label{eq:form-inequality}
\Lambda(k)=\min\Big\{\gamma\in\R:\ \cE_k[\varphi]+\gamma\|\varphi\|^2_{\Ltwo}\ge0
\ \text{ for all }\varphi\in\Cc\Big\},
\end{equation}
in which every feasible $\gamma$ is an upper bound. For each fixed test function $\varphi$, the constraint in \eqref{eq:form-inequality} is a half-line in $\gamma$, so that \eqref{eq:form-inequality} is a linear program in the single variable $\gamma$ with infinitely many constraints. Equivalently, it asks for the smallest $\gamma$ such that $\gamma-\cL_k\succeq0$ in the sense of quadratic forms.  We aim to replace the constraint in \eqref{eq:form-inequality} by a pointwise condition on $\R^d$. The idea is to add to the integrand of $\cE_k[\varphi]+\gamma\|\varphi\|^2_{\Ltwo}$
a term that depends on a free vector field and whose integral vanishes for every test function, and then to choose the field so that the new integrand is pointwise nonnegative. From now on, we fix the tilt $k\in\R$ and drop it from $\Lambda$ and $\hs$,
writing $\Lambda:=\Lambda(k)$ and $\hs:=\hs_k$, so that $\cL_k\hs=\Lambda\hs$. The dependence on $k$ is made explicit again in Section~\ref{sec:numerics}, where the tilt varies.
Let $\ba\in C^1(\R^d;\R^d)$ and $\varphi\in\Cc$. The field
$e^{-V/\varepsilon}\ba\varphi^2$ is continuously differentiable with compact support, so its divergence integrates to zero. Expanding the divergence by the product rule yields the \emph{null-Lagrangian identity}
\begin{equation}\label{eq:null-lagrangian}
0 = Z^{-1}\int_{\R^d}\dvg\big(e^{-V/\varepsilon}\ba\varphi^2\big)\dd x = \int_{\R^d}\Big(\varphi^2\dvg\ba+2\varphi\,\ba\cdot\nabla\varphi-\frac1\varepsilon(\nabla V\cdot\ba)\varphi^2\Big)\dd\pi.
\end{equation}
Note that the integrand in \eqref{eq:null-lagrangian} need not vanish pointwise. Subtracting \eqref{eq:null-lagrangian} from \eqref{eq:form}, we obtain
\begin{align}\label{eq:form-plus-null}
\cE_k[\varphi]&=\int_{\R^d}\Big[\varepsilon|\nabla\varphi|^2-2\varphi\,\ba\cdot\nabla\varphi-\Big(kf+\dvg\ba-\frac1\varepsilon\nabla V\cdot\ba\Big)\varphi^2\Big]\dd\pi \\
&=\int_{\R^d}
\varepsilon\Big|\nabla\varphi-\frac{\ba}\varepsilon\varphi\Big|^2-\cG\ba\,\varphi^2
\dd\pi
\end{align}
with
\begin{equation}\label{eq:G}
\cG\ba\coloneqq kf+\dvg\ba-\frac1\varepsilon\nabla V\cdot\ba+\frac1\varepsilon|\ba|^2 .
\end{equation}
Consequently, the Rayleigh quotient \eqref{eq:rayleigh-scgf} can be written, for every $\ba\in C^1(\R^d;\R^d)$, as
\begin{equation}\label{eq:rayleigh-null}
\Lambda=\sup_{0\neq\varphi\in\Cc}\frac{\displaystyle\int_{\R^d}\cG\ba\,\varphi^2\dd\pi-\varepsilon\int_{\R^d}\Big|\nabla\varphi-\frac{\ba}\varepsilon\varphi\Big|^2\dd\pi}{\|\varphi\|^2_{\Ltwo}} .
\end{equation}
For each $\varphi$, the numerator in \eqref{eq:rayleigh-null} equals
$-\mathcal E_k[\varphi]$ and therefore does not depend on $\ba$. The field only
splits it into the potential term $\int\cG\ba\,\varphi^2\,\mathrm d\pi$  and a nonpositive term. Dropping the
nonpositive term in \eqref{eq:rayleigh-null} yields the following bound.

\begin{proposition}\label{prop:certificate}
For every $\ba\in C^1(\R^d;\R^d)$, it holds
\begin{equation}\label{eq:certificate}
\Lambda\le\sup_{x\in\R^d}\cG\ba(x).
\end{equation}
In particular, if $\gamma-\cG\ba\ge0$ on $\R^d$ for some $\gamma\in\R$, then $\Lambda\le\gamma$.
\end{proposition}

\begin{proof}
For $0\neq\varphi\in\Cc$, we get
\[
\frac{\int_{\R^d}\cG\ba\,\varphi^2\dd\pi-\varepsilon\int_{\R^d}\big|\nabla\varphi-\frac{\ba}\varepsilon\varphi\big|^2\dd\pi}{\|\varphi\|^2_{\Ltwo}}\le\frac{\int_{\R^d}\cG\ba\,\varphi^2\dd\pi}{\|\varphi\|^2_{\Ltwo}}\le\sup_{x\in\R^d}\cG\ba(x),
\]
and taking the supremum over $\varphi$ yields the assertion by \eqref{eq:rayleigh-null}.
\qed\end{proof}

Proposition~\ref{prop:certificate} gives a sufficient condition for $\Lambda\le\gamma$ that can be checked pointwise, namely $\cG\ba\le\gamma$ on $\R^d$. We call such a pair $(\gamma,\ba)$ a \emph{certificate} for
$\Lambda\le\gamma$, and $\ba$ its \emph{certificate field}. For a given field $\mathbf a$, this condition is in general not necessary: the proof drops the nonpositive term in \eqref{eq:rayleigh-null} and bounds $\cG\ba$ by its supremum. Formally, both steps are sharp only if 
the square vanishes $\pi$-a.e., that is, $\ba=\varepsilon\nabla\log\varphi$, 
and  $\cG\ba$ is a constant. This suggests considering logarithmic gradient fields, for which $\cG\ba$ can be expressed through the tilted generator.

\begin{lemma}\label{lem:supersolution}
Let $h\in C^2(\R^d)$ with $h>0$, and  $\ba=\varepsilon\nabla\log h$. Then it holds
\[
\cG\ba=\frac{\cL_kh}{h}\qquad\text{on }\R^d .
\]
Consequently, $\cG\ba\le\gamma$ on $\R^d$ if and only if $\cL_kh\le\gamma h$ on $\R^d$.
\end{lemma}

\begin{proof}
Since $\ba=\varepsilon\nabla h/h$, we have 
\(\
\dvg\ba=\varepsilon\Delta h/h-\varepsilon^{-1}|\ba|^2, \quad \varepsilon^{-1}\nabla V\cdot\ba=\nabla V\cdot\nabla h/h.
\)
Substituting this into \eqref{eq:G} gives 
\[\cG\ba=kf+(\varepsilon\Delta h-\nabla V\cdot\nabla h)/h= \frac{\cL_kh}{h}.\tag*{\qed}\]
\end{proof}

The function $\cG\ba$ has also a dynamical meaning: for sufficiently regular $h$,
\[
\cG\ba(x)=\frac{\cL_kh(x)}{h(x)}=\frac{\mathrm{d}}{\mathrm{d}t}\Big|_{t=0}\log P^k_th(x),
\]
so that $\cG\ba(x)$ is the instantaneous exponential growth rate at $x$ of the Feynman--Kac evolution \eqref{evo} started from $h$. A distinguished choice for $h$ is the principal eigenfunction $\hs$ from 
Theorem \ref{thm:spectral}. 
\begin{theorem}\label{thm:exact}
Let $\hs$ be the normalized eigenfunction of the smallest eigenvalue of $-\cL_k$.
Then, with $\psi^\star\coloneqq\varepsilon\log\hs$, the field
$\ba^\star\coloneqq\nabla\psi^\star$, which we call the
\emph{exact certificate field}, is smooth and satisfies
\begin{equation}\label{eq:exact}
\cG\ba^\star\equiv\Lambda\qquad\text{on }\R^d .
\end{equation}
Consequently, it holds
\begin{equation}\label{eq:supinf}
\Lambda=\min_{\ba\in C^1(\R^d;\R^d)}\ \sup_{x\in\R^d}\cG\ba(x).
\end{equation}
Moreover, for every $\ba\in C^1(\R^d;\R^d)$ such that $\ba$ and $\dvg\ba$ grow
at most polynomially,
\begin{equation}\label{eq:stability}
\sup_{x\in\R^d}\cG\ba(x)-\Lambda\ \ge\ \frac1\varepsilon\int_{\R^d}
|\ba-\ba^\star|^2(h^\star)^2\dd\pi .
\end{equation}
In particular, $\ba^\star$ is the unique minimizer in this class.
\end{theorem}

\begin{proof}
By Theorem~\ref{thm:spectral}(i), the function
$\hs$ is smooth and strictly positive, so that
$\ba^\star$ is smooth.
Lemma~\ref{lem:supersolution} with $h=\hs$ gives $\cG\ba^\star=\cL_k\hs/\hs=\Lambda$. By Proposition~\ref{prop:certificate}, the right-hand side of \eqref{eq:supinf} is at least $\Lambda$, and $\ba=\ba^\star$ attains this value.

For \eqref{eq:stability}, we insert $\varphi=h^\star$ into \eqref{eq:rayleigh-null}.
Since $\nabla h^\star-\varepsilon^{-1}\ba h^\star
=\varepsilon^{-1}(\ba^\star-\ba)h^\star$ and the Rayleigh quotient of $h^\star$
equals $\Lambda$, this gives $\int\cG\ba\,(h^\star)^2\dd\pi
=\Lambda+\varepsilon^{-1}\int|\ba-\ba^\star|^2(h^\star)^2\dd\pi$, and the
left-hand side is at most $\sup\cG\ba$ since $\|h^\star\|_{L^2(\pi)}=1$.
Inserting $h^\star$, which is not compactly supported, is justified by a cutoff
argument: by the proof of Lemma~\ref{lem:eigen-growth}, $(h^\star)^2\rho\le
Ce^{-(1-2\beta)V/\varepsilon}$ outside a ball for any $\beta\in(0,\frac12)$,
while all other factors grow polynomially. If $\sup\cG\ba=\Lambda$, the
right-hand side of \eqref{eq:stability} vanishes, so that $\ba=\ba^\star$
everywhere by continuity.
\qed\end{proof}
Since $\mathbf a^\star$ is a gradient field, Lemma~\ref{lem:supersolution} shows that restricting \eqref{eq:supinf} to fields $\mathbf a=\varepsilon\nabla\log h$ gives the Donsker--Varadhan characterization \[\Lambda=\inf_{h>0}\sup_x\mathcal L_kh(x)/h(x)\] of the principal eigenvalue~\cite{DonskerVaradhanPNAS}, whose objective is not convex in $h$, whereas $\mathcal G_{\mathbf a}$ is convex in $\mathbf a$.

\begin{remark}
The null-Lagrangian term in \eqref{eq:null-lagrangian} is the analogue in
$L^2(\pi)$ on $\R^d$ of the pointwise dual relaxation
of~\cite[Thm.~4.3]{ChernyavskyBramburgerFantuzziGoluskin2023} for Dirichlet
eigenvalues on bounded domains. Specific to our setting are the noncompact
domain, the identification of the optimal field with $\varepsilon\nabla\log h^\star$
(Theorem~\ref{thm:exact}), and the use of the field as an importance-sampling
drift (Section~\ref{sec:IS}). \hfill $\diamond$
\end{remark}

\begin{example}[Ornstein--Uhlenbeck process]\label{ex:OU-certificate}
For the setting in Example~\ref{ex:OU}, the exact certificate field is the constant field $\ba^\star=\varepsilon(\log \hs_k)'=\varepsilon k$. Indeed, \eqref{eq:G} gives
\[
\cG\ba^\star=kx+0-\frac1\varepsilon\,x\cdot\varepsilon k+\frac1\varepsilon(\varepsilon k)^2=\varepsilon k^2=\Lambda .
\qquad \qquad  \diamond\] 
\end{example}
\section{SOS certificates and SDP realizations}\label{sec:SOS}

By Theorem~\ref{thm:exact}, the
SCGF is the optimal value of the convex problem
\begin{equation}\label{eq:residual}
\begin{aligned}
\Lambda&=\min_{\gamma\in\R,\;\ba\in C^1(\R^d;\R^d)}
\Bigl\{\gamma:\ p_{\gamma,\ba}(x)\ge0\quad\text{for all }x\in\R^d\Bigr\},\\
&\qquad p_{\gamma,\ba}\coloneqq\gamma-\cG\ba
=\gamma-kf-\dvg\ba+\frac1\varepsilon\nabla V\cdot\ba-\frac1\varepsilon|\ba|^2,
\end{aligned}
\end{equation}
whose minimum is attained at $(\Lambda,\ba^\star)$. Every feasible pair
$(\gamma,\ba)$ certifies $\Lambda\le\gamma$. The problem has infinitely many unknowns, the field, and one constraint for each $x\in\R^d$. We obtain computable upper bounds in two steps: restricting $\ba$ to a
finite-dimensional family gives a semi-infinite problem, and replacing the pointwise nonnegativity by a sum-of-squares condition gives a semidefinite program.

If we restrict ourselves to $\ba\in\R[x]^d$, then $p_{\gamma,\ba}$ is itself a polynomial, and the constraint in \eqref{eq:residual} becomes a problem of certifying global nonnegativity of a polynomial on the noncompact set $\R^d$.
Deciding whether a polynomial is globally nonnegative is NP-hard in general,
already for polynomials of degree four~\cite{MurtyKabadi}. A tractable sufficient condition is that the polynomial is a sum of squares, which amounts to a semidefinite constraint on its coefficients~\cite{Parrilo2003,Lasserre2001}.
Recall that a polynomial $\sigma\in\R[x]$ is a \emph{sum of squares} (SOS), written
$\sigma\in\Sigma[x]$, if 
$$\sigma=\sum_j q_j^2 \quad  \text{for } q_j \in \mathbb R[x].$$  
Clearly, SOS polynomials are nonnegative on $\R^d$, and the above decomposition is an SOS certificate of the nonnegativity of $\sigma$. The converse fails in general.

On compact sets, however, strict positivity can be certified by weighted
sums of squares: by Putinar's Positivstellensatz \cite{Putinar}, every
polynomial that is positive on an Archimedean compact semialgebraic set
$\{g_1\ge0,\dots,g_r\ge0\}$ has the form
$\sigma_0+\sum_{i=1}^r\sigma_i g_i$ with $\sigma_i\in\Sigma[x]$. Unfortunately, we need the nonnegativity condition on the noncompact set $\R^d$. In the next subsection, we address this difficulty by rational SOS certificates.
\vspace{-2mm}
\subsection{Rational SOS certificate}

We say that $p\in\R[x]$ admits a \emph{rational SOS certificate with uniform
denominator}, if there exists $N\in\N_0$ such that
\begin{equation}\label{eq:denominator-sos}
\theta^N p \in\Sigma[x], \qquad \theta(x) \coloneqq 1+|x|^2,
\end{equation}
that is, $p=\sigma/\theta^N$ with $\sigma\in\Sigma[x]$, where the denominator
is always a power of the fixed polynomial $\theta$; see, for example,
\cite{Reznick,PutinarVasilescu,MaiLasserreMagron}.
Since $\theta > 0$, this implies $p \ge 0$ on $\mathbb{R}^d$. Conversely, nonnegativity of $p$ on $\mathbb{R}^d$ does, in general, not
guarantee such a certificate. The following proposition, a nonhomogeneous version of Reznick's
uniform-denominator theorem~\cite{Reznick}, gives a sufficient condition by requiring strict positivity of $p$ on $\R^d$ and at infinity, i.e.\ a positive
definite leading homogeneous part.

\begin{proposition}\label{thm:reznick}
Let $p \in \R[x]$ fulfill $p>0$ on $\R^d$, and let its leading homogeneous part be positive definite. Then, there exists $N\in\N_0$ such that $\theta^N p\in\Sigma[x]$.
\end{proposition}
\begin{proof}
Since its leading homogeneous part is positive definite, $p$ has even
degree $D$, and its homogenization $P(x_0,x):=x_0^Dp(x/x_0)$ is positive
on $\R^{d+1}\setminus\{0\}$: for $x_0\ne0$ because $p>0$, and for $x_0=0$
because $P(0,\cdot)$ is the leading homogeneous part of $p$.
By Reznick's uniform-denominator theorem \cite{Reznick}, there is
$N\in\N$ with $(x_0^2+|x|^2)^N P\in\Sigma[x_0,x]$.
Setting $x_0=1$ maps squares to squares and gives $\theta^Np\in\Sigma[x]$.
\qed\end{proof}

\begin{remark}
For polynomials that are merely nonnegative on $\mathbb{R}^d$, a rational SOS
certificate $\theta^N p \in \Sigma[x]$ need not exist. In general, only
perturbed representations $\theta^N (p + \eta\, \theta^{D/2}) \in \Sigma[x]$
with $\eta > 0$ are available \cite{PutinarVasilescu}, where $D$ is the degree of $p$. This is why Theorem~\ref{thm:completeness} will construct fields with a strict margin $c\,\theta^{2m-1}$, so that the residual is strictly positive with positive definite leading homogeneous part and Proposition~\ref{thm:reznick} applies. \hfill $\diamond$
\end{remark}

Since the exact certificate field $\ba^\star$ from Theorem~\ref{thm:exact}
can be nonpolynomial (Example~\ref{ex:nonpolynomial-double-well}), we cannot expect polynomial fields $\ba \in \R[x]^d$ to yield sharp bounds, i.e., in general even the best bound $\gamma$ obtainable from such fields is strictly larger than $\Lambda$. This motivates the use of rational fields of the form
\begin{equation}\label{eq:rational-field}
\ba=\frac{\bb}{\theta^\ell},\qquad\bb\in\R[x]^d,\qquad\ell\in\N_0 .
\end{equation}
Substituting \eqref{eq:rational-field} into  \eqref{eq:residual} and multiplying with $\theta^{2\ell}$ yields the polynomial
\begin{equation}\label{eq:Pi}
\Pi_\ell(\gamma,\bb)\coloneqq\theta^{2\ell}\,p_{\gamma,\bb/\theta^\ell}=\theta^{2\ell}(\gamma-kf)-\theta^\ell\dvg\bb+\ell\,\theta^{\ell-1}\nabla\theta\cdot\bb+\frac{\theta^\ell}\varepsilon\nabla V\cdot\bb-\frac1\varepsilon|\bb|^2 .
\end{equation}
Since $\theta>0$ on $\R^d$,
we have
$
p_{\gamma,\bb/\theta^\ell}\ge0$ if and only if $\Pi_\ell(\gamma,\bb)\ge0.
$
For $\ell=0$, we recover the polynomial case, $\Pi_0(\gamma,\bb)=p_{\gamma,\bb}$.

\begin{proposition}\label{prop:degree-cap}
Suppose that Assumption~\ref{assume:potential} is fulfilled and  that $f \in \R[x]$ with $\deg f\le 4m-3$. Let $\ell\in\N_0$. If $\Pi_\ell(\gamma,\bb)\ge0$ on $\R^d$ for some $\gamma\in\R$, then $\deg\bb\le2\ell+2m-1$. In particular, for $\ell=0$, any polynomial field $\ba\in\R[x]^d$ with $p_{\gamma,\ba}\ge0$ on $\R^d$ satisfies $\deg\ba\le2m-1$.
\end{proposition}

\begin{proof}
Let $2 \ell + B \coloneqq\deg\bb$ and assume towards a contradiction that $B \ge 2m$. The five terms in \eqref{eq:Pi} have degrees at most
$4\ell+4m-3$, $4\ell+B-1$, $4\ell+B-1$, $4\ell+B + 2m-1$, and $4\ell + 2B$.
The first four are smaller than $4\ell + 2B$. Hence the leading homogeneous part of $\Pi_\ell(\gamma,b)$
is $-\varepsilon^{-1}|b_{2\ell+B}|^2$, where $b_{2\ell+B}$
denotes the leading homogeneous part of $b$.
Since a polynomial that is nonnegative on $\R^d$ has a nonnegative leading homogeneous part, this is a contradiction. 
\qed\end{proof}

For $\ell = 0$, Proposition \ref{prop:degree-cap} shows that increasing the allowed polynomial degree beyond $2m-1$ leaves the feasible class unchanged. The exact certificate field $\ba^\star$ may lie outside this class. For $\ell >0$, the numerator degree can increase with $\ell$, while the rational field still grows at most $O(|x|^{2m-1})$ at infinity.

\subsection{Affine lift and SDP}

Now we explain how, for fixed $\ell \in \mathbb{N}_0$, the condition
\[
  \Pi_\ell(\gamma,\bb) \ge 0 \qquad \text{on } \R^d
\]
leads to a semidefinite program.
For fixed $\ell$, the certificate field is
$\ba = \bb/\theta^\ell$ with $\deg \bb \le 2\ell + 2m - 1$, where  this degree bound excludes no feasible field by Proposition~\ref{prop:degree-cap}.
The unknowns are thus $\gamma \in \R$ and the finitely many coefficients of
$\bb$. By \eqref{eq:Pi}, we know that $\Pi_\ell(\gamma,\bb)$ is a polynomial in $x$ whose
coefficients depend affinely on these unknowns, except for the quadratic term
$-\varepsilon^{-1}|\bb|^2$.

Since deciding global nonnegativity of a
polynomial is intractable in general, we impose the sufficient condition
\begin{equation} \label{ab}
  \theta^N \Pi_\ell(\gamma,\bb) \in \Sigma[x].
\end{equation}
Proposition~\ref{thm:reznick} guarantees that a
suitable $N \in \N_0$ exists such that \eqref{ab} holds, whenever $\Pi_\ell(\gamma,\bb)$ is strictly positive with
positive definite leading homogeneous part.
As $\theta > 0$, relation \eqref{ab} implies $\Pi_\ell(\gamma,\bb) \ge 0$ on $\R^d$, hence
$\mathcal{G}\ba \le \gamma$ for $\ba = \bb/\theta^\ell$ and, by
Proposition~\ref{prop:certificate}, we have $\Lambda \le \gamma$. 

By \eqref{eq:Pi}, the polynomial $\Pi_\ell(\gamma,\bb)$ depends affinely on the unknowns $(\gamma,\bb)$, except for the term $-\varepsilon^{-1}|\bb|^2$. We split
\begin{align}\label{eq:Aell}
\Pi_\ell(\gamma,\bb) &= A_\ell(\gamma,\bb) - \frac1\varepsilon |\bb|^2,
\\
A_\ell(\gamma,\bb) &:= \theta^{2\ell}(\gamma - kf) - \theta^\ell \dvg\bb
+ \ell\,\theta^{\ell-1}\nabla\theta\cdot\bb + \frac{\theta^\ell}{\varepsilon}\nabla V\cdot\bb ,
\end{align}
where $A_\ell(\gamma,\bb)\in\mathbb R[x]$ is affine in $(\gamma,\bb)$.
To remove the quadratic term, we introduce auxiliary variables $y\in\mathbb R$ and $z\in\mathbb R^d$ and define the \emph{lifted polynomial}
\begin{equation}\label{eq:lift}
\widehat\Pi_\ell(\gamma,\bb)(x,y,z) := A_\ell(\gamma,\bb)(x)\,y^2 - 2y\, \bb(x)\cdot z + \varepsilon |z|^2
\;\in \mathbb R[x,y,z].
\end{equation}
Its coefficients are affine in $(\gamma,\bb)$.
Completing the square in $z$ gives
\begin{equation}\label{eq:lift-identity}
\widehat\Pi_\ell(\gamma,\bb)(x,y,z) = \Pi_\ell(\gamma,\bb)(x)\, y^2 + \varepsilon\Big| z - \frac{y}{\varepsilon}\, \bb(x)\Big|^2 .
\end{equation}
By the following proposition, we may replace \eqref{ab} by the equivalent condition $\theta^N\widehat\Pi_\ell(\gamma,\bb)\in\Sigma[x,y,z]$.

\begin{proposition}\label{lem:lift}
For all $\gamma\in\mathbb R$, $\bb\in\mathbb R[x]^d$ and $\ell, N\in\mathbb N_0$, it holds
\[
\theta^N \widehat\Pi_\ell(\gamma,\bb) \in \Sigma[x,y,z]
\quad\Longleftrightarrow\quad
\theta^N \Pi_\ell(\gamma,\bb) \in \Sigma[x].
\]
\end{proposition}

\begin{proof}
``$\Leftarrow$'': Let $\theta^N\Pi_\ell(\gamma,\bb) = \sum_j q_j^2$ with $q_j\in\mathbb R[x]$. The multiplier $\theta^N = (1+x_1^2+\dots+x_d^2)^N$ is a product of sums of squares and hence a sum of squares, say $\theta^N = \sum_\nu t_\nu^2$. By \eqref{eq:lift-identity},
\[
\theta^N\widehat\Pi_\ell(\gamma,\bb) = \sum_j (y\,q_j)^2 + \varepsilon\sum_{\nu}\sum_{i=1}^d \Big(t_\nu\big(z_i - \tfrac{y}{\varepsilon}\bb_i\big)\Big)^2 \in \Sigma[x,y,z].
\]
``$\Rightarrow$'': Substituting the polynomials $y = 1$ and $z = \bb(x)/\varepsilon$ maps squares in $\mathbb R[x,y,z]$ to squares in $\mathbb R[x]$. By \eqref{eq:lift-identity}, it maps $\theta^N\widehat\Pi_\ell(\gamma,\bb)$ to $\theta^N\Pi_\ell(\gamma,\bb)$.
\qed\end{proof}

\noindent\textbf{Semidefinite programs.}
A polynomial $p\in\R[w]$ is a sum of squares if and only if
$p=v^\top G\,v$ for some positive semidefinite \emph{Gram matrix}
$G\succeq0$, where $v$ is a vector of monomials containing all monomials
that can occur in the squares of a decomposition of $p$
\cite{ChoiLamReznick1995,Lasserre2001,Parrilo2003}. Matching
coefficients in $p=v^\top Gv$ gives linear equations in the entries of
$G$, so $p\in\Sigma[w]$ is the feasibility of a linear matrix inequality
(LMI), that is, a semidefinite program (SDP), which interior-point methods
solve to a prescribed accuracy in polynomial time
\cite{VandenbergheBoyd1996}. When the coefficients of $p$ depend affinely on
further unknowns, as those of $\theta^N\widehat\Pi_\ell(\gamma,\bb)$ depend
on $(\gamma,\bb)$, the condition remains an LMI in these unknowns jointly
with $G$.

\begin{example}[Ornstein--Uhlenbeck process]\label{ex:OU-SDP}
For the setting in Example~\ref{ex:OU} with $m=1$, we consider $\ell = N = 0$. Then, by Proposition~\ref{prop:degree-cap}, we can restrict our attention to $\ba=\bb=a_0+a_1x$.  Then the lifted polynomial \eqref{eq:lift} is
\[
\widehat\Pi_0(\gamma,\ba)(x,y,z) = \varepsilon z^2 - 2(a_0 + a_1x)\,yz + \Big(\gamma - a_1 + \Big(\frac{a_0}{\varepsilon} - k\Big)x + \frac{a_1}{\varepsilon}x^2\Big)y^2 
\]
and $v = (y, xy, z)^\top$. The Gram representation $\widehat\Pi_0(\gamma,\ba) = v^\top G v$ holds with
\[
G = \begin{pmatrix}
\gamma - a_1 & \frac12\big(\frac{a_0}{\varepsilon} - k\big) & -a_0\\[2pt]
\frac12\big(\frac{a_0}{\varepsilon} - k\big) & \frac{a_1}{\varepsilon} & -a_1\\[2pt]
-a_0 & -a_1 & \varepsilon
\end{pmatrix}.
\]
Each of the monomials $y^2, xy^2, x^2y^2, yz, xyz$ and $z^2$ arises from exactly one pair of entries of $v$. Therefore this Gram matrix is unique, and its entries are affine in the decision variables $(\gamma, a_0, a_1)$. Hence the condition $\widehat\Pi_0(\gamma,\ba)\in\Sigma[x,y,z]$ is the LMI $G\succeq 0$. For the exact certificate field $a_0 = \varepsilon k$, $a_1 = 0$, see Example \ref{ex:OU-certificate},
the matrix $G$ reduces to the $2\times 2$ block
$\begin{pmatrix}\gamma & -\varepsilon k\\ -\varepsilon k & \varepsilon\end{pmatrix}$ in the coordinates $(y,z)$, which is positive semidefinite if and only if $\gamma\ge\varepsilon k^2 = \Lambda$. Thus the lowest level of the hierarchy is already exact for this example. \hfill$\diamond$
\end{example}

\noindent\textbf{Gradient fields.}
By Theorem~\ref{thm:exact}, the exact certificate field $\ba^\star$ is a gradient field, so restricting the minimization in \eqref{eq:supinf} to gradient fields does not change its value. More importantly, the importance-sampling estimators of Section~\ref{sec:IS} require gradient fields $\ba=\varepsilon\nabla\log h$. We therefore restrict ourselves to such fields. Since $\R^d$ is simply connected, a $C^1$ field is a gradient field if and only if it is curl-free, that is,
\[
\partial_i\ba_j=\partial_j\ba_i,\qquad1\le i<j\le d,
\]
and in this case $\ba=\nabla\psi=\varepsilon\nabla\log h$ with $h\coloneqq e^{\psi/\varepsilon}>0$. For a rational field $\ba=\bb/\theta^\ell$, these conditions are equivalent, after multiplication by $\theta^{\ell+1}$, to
\begin{equation}\label{eq:curl}
\theta(\partial_i\bb_j-\partial_j\bb_i)-\ell \, \big((\partial_i\theta)\bb_j-(\partial_j\theta)\bb_i\big)=0,\qquad1\le i<j\le d ,
\end{equation}
which are linear in the coefficients of $\bb$ and therefore preserve the semidefinite structure.

\subsection{SDP hierarchy} 
Next, we deal with a hierarchy of SDPs related to an increasing sequence of $\ell \in \N_0$.
Collecting the rational fields \eqref{eq:rational-field}, the affine lift \eqref{eq:lift} with the multiplier $\theta^N$, and the linear constraints \eqref{eq:curl}, we arrive at the following family of semidefinite programs: 
\begin{equation}\label{eq:hierarchy}
\Lambda_{\ell,N}\coloneqq\inf_{\gamma,\bb}\left\{\gamma:\
\begin{array}{l}
\deg\bb\le2\ell+2m-1,\\[1mm]
\theta^N\widehat\Pi_\ell(\gamma,\bb)\in\Sigma[x,y,z],\\[1mm]
\theta(\partial_i\bb_j-\partial_j\bb_i)-\ell\big((\partial_i\theta)\bb_j-(\partial_j\theta)\bb_i\big)=0,\quad1\le i<j\le d
\end{array}\right\},
\end{equation}
with the convention $\inf\emptyset=+\infty$, and we write $\Lambda_\ell\coloneqq\Lambda_{\ell,\ell}$. Thus \eqref{eq:hierarchy} is an inner approximation of \eqref{eq:residual}: it
restricts $\ba$ to rational gradient fields $\bb/\theta^\ell$ of bounded
degree and replaces the nonnegativity of
$\Pi_\ell(\gamma,\bb)=\theta^{2\ell}p_{\gamma,\bb/\theta^\ell}$ by the sufficient sum-of-squares condition on its lift. Its feasible set is therefore contained in that of \eqref{eq:residual}, so
every feasible pair $(\gamma,\bb)$ yields $\Lambda\le\Lambda_{\ell,N}\le\gamma$.

\begin{lemma}\label{lem:monotone}
The values $\Lambda_{\ell,N}$ are nonincreasing  both in $N$ and $\ell$. In particular, the sequence  $(\Lambda_\ell)_{\ell\in\N}$ is nonincreasing.
\end{lemma}

\begin{proof}
Let $(\gamma,\bb)$ be feasible at $(\ell,N)$. Since $\theta\in\Sigma[x]$, the polynomial \\
$\theta^{N+1}\widehat\Pi_\ell(\gamma,\bb)=\theta\cdot\theta^N\widehat\Pi_\ell(\gamma,\bb)$ is again a sum of squares, so that $(\gamma,\bb)$ is feasible at $(\ell,N+1)$.

For the level, we write the same field with one more power of $\theta$, namely $\bb/\theta^\ell=\theta\bb/\theta^{\ell+1}$, where $\deg(\theta\bb)\le2(\ell+1)+2m-1$. The field is unchanged, hence still a gradient field, so that $\theta\bb$ satisfies \eqref{eq:curl} at level $\ell+1$. Moreover, \eqref{eq:Pi} gives $\Pi_{\ell+1}(\gamma,\theta\bb)=\theta^2\,\Pi_\ell(\gamma,\bb)$, and hence
\[
\theta^N\Pi_{\ell+1}(\gamma,\theta\bb)=\theta^2\cdot\theta^N\Pi_\ell(\gamma,\bb)\in\Sigma[x].
\]
By Proposition \ref{lem:lift}, the pair $(\gamma,\theta\bb)$ is feasible at $(\ell+1,N)$. Taking the infimum over feasible pairs proves both monotonicity statements. The last assertion follows from $\Lambda_{\ell+1}=\Lambda_{\ell+1,\ell+1}\le\Lambda_{\ell+1,\ell}\le\Lambda_{\ell,\ell}=\Lambda_\ell$.
\qed\end{proof}

\noindent\textbf{Convergence of the hierarchy.}
It remains to show that the hierarchy in $\ell$ recovers $\Lambda$. By Lemma~\ref{lem:monotone} and Proposition~\ref{prop:certificate}, the sequence $(\Lambda_\ell)_{\ell\in\N}$ is nonincreasing and bounded from below by $\Lambda$, so it suffices to find, for every $\gamma>\Lambda$, a single feasible pair $(\gamma,\bb)$ at some level. The natural candidate is an approximation of the exact certificate field $\ba^\star$, which attains $\cG\ba^\star\equiv\Lambda$ by Theorem~\ref{thm:exact}.

Two features make this nontrivial. First, $\ba^\star$ is in general not rational. It must therefore be approximated by rational fields, and the approximation must control $\cG\ba$, which involves $\dvg\ba$ and $|\ba|^2$, globally on the noncompact set $\R^d$. Second, Proposition~\ref{thm:reznick} only applies to strictly positive polynomials with positive definite leading homogeneous part. Therefore, we need a field with a strict margin that grows at infinity as
\[
\cG\ba\le\gamma-c\,\theta^{2m-1},\qquad c > 0,
\]
rather than merely $\cG\ba\le\gamma$.
Our construction combines three ingredients. 
\begin{enumerate}
 \item  \emph{Cutoff of $\ba^\star$}: we replace the potential $\psi^\star$ of $\ba^\star$ by $\chi_R\psi^\star$, where $\chi_R$ is a smooth cutoff function equal to $1$ on the ball $B_R$ and to $0$ outside $B_{2R}$. On $B_R$ nothing changes, and outside $B_{2R}$ the field vanishes. The error on the annulus $R\le|x|\le2R$ involves $\psi^\star$ and $\nabla\psi^\star$ multiplied by derivatives of $\chi_R$, and it must be small compared with $\theta^{2m-1}$, which grows like $|x|^{4m-2}$. This requires growth estimates on the principal eigenfunction.
 \item \emph{Anchor field}: the anchor field $\ba_c\coloneqq\frac12\nabla V$ satisfies $\cG\ba_c=-U_k$, where $U_k$ is defined in~\eqref{eq:schrodinger}. Since $U_k$ grows like $|x|^{4m-2}$, the anchor has a large margin at infinity. Since $\cG$ is convex in the field, a small convex combination with the anchor absorbs the cutoff error and produces the strict margin.
 \item \emph{Rational approximation}: the cutoff potential has compact support, and via stereographic projection, which compactifies $\R^d$ to the sphere, compactly supported smooth functions can be approximated in $C^2(\R^d)$ by rational functions with denominators $\theta^\ell$. Since $\cG\ba$ only involves $\ba$ and its first derivatives, an approximation of the potential in $C^2(\R^d)$ controls $\cG$ uniformly.
\end{enumerate}
Lemma~\ref{lem:eigen-growth} in Appendix~\ref{app:sos} provides the required estimates $\log h^\star=o(|x|^{2m})$ and $|\nabla\log h^\star|\le C(1+|x|)^{2m-1}$.
The first says that $\varepsilon\log h^\star$ grows strictly slower than $V$, and the second that $\ba^\star$ grows at most like $\nabla V$, in accordance with the
degree cap. With these estimates, the three ingredients above yield the
following completeness result, whose proof is given in Appendix~\ref{app:sos}.

\begin{theorem}\label{thm:completeness}
Suppose that Assumption~\ref{assume:potential} is fulfilled and that $f \in \R[x]$ with $\deg f\le 4m-3$. For every $\gamma>\Lambda$, there exist $\ell\in\N_0$, $\bb\in\R[x]^d$ with $\deg\bb\le2\ell+2m-1$ satisfying \eqref{eq:curl}, and $c>0$ such that
\begin{equation}\label{eq:completeness-margin}
\cG(\bb/\theta^\ell)\le\gamma-c\,\theta^{2m-1}\qquad\text{on }\R^d .
\end{equation}
\end{theorem}

The field constructed in the proof is the gradient of a rational function, so that it satisfies the constraints \eqref{eq:curl} of the hierarchy. The strict margin $c\,\theta^{2m-1}$ in \eqref{eq:completeness-margin} is exactly what turns Theorem~\ref{thm:completeness} into a statement about sums of squares.

\begin{theorem}\label{thm:convergence}
Under the assumptions of Theorem~\ref{thm:completeness}, it holds $\Lambda_{\ell,\ell}\downarrow\Lambda$ as $\ell\to\infty$.
\end{theorem}

In particular, replacing the pointwise condition $\cG\ba\le\gamma$ by rational SOS representations over gradient fields loses nothing in the limit.

In~\cite[Thm.~4.3]{ChernyavskyBramburgerFantuzziGoluskin2023},
convergence of SOS bounds with polynomial fields is proved for principal Dirichlet eigenvalues on bounded semialgebraic domains with polynomial
data and an Archimedean quadratic module, by means of Putinar's Positivstellensatz. On $\R^d$ this argument is not available, and
Proposition~\ref{prop:degree-cap} gives a degree cap for polynomial certificate fields, and Example~\ref{ex:nonpolynomial-double-well} shows that the exact field can lie outside this class. Theorem~\ref{thm:convergence} therefore relies on
rational fields with denominators $\theta^\ell$ and on Reznick's uniform denominators in place of Putinar's theorem.
\section{Importance sampling from certificates}\label{sec:IS}
In this section, we aim to find an efficient estimator for $z_T(x)$ in \eqref{eq:z}.
We will apply the certificates consisting of an
admissible gradient field $\ba=\varepsilon\nabla\log h$ together with the bound
$\gamma\ge\sup_{y}\cG\ba(y)\ge\Lambda$ that it certifies from the previous sections.
\\[1ex]
\textbf{Plain Monte Carlo} estimates $z_T(x)$ by simulating $K$ independent paths and
averaging their weights
\[
  \hat z_T := \frac{1}{K} \sum_{i=1}^K e^{kTA_T^{(i)}}.
\]
This is an unbiased estimator, $\mathbb{E}_x[\hat z_T] = z_T(x)$. However, it fails to be a good estimator for the following reason: 
by \eqref{eq:typical}, almost all simulated paths are typical with $A_T^{(i)} \approx \bar f$ and
weight about $e^{kT\bar f}$. By the large deviation principle \eqref{eq:ldp}, a path with $A_T\approx\xi_k$ appears with probability about
$e^{-TI(\xi_k)}$, so among $K$ paths one expects about
$
  K\, e^{-TI(\xi_k)}
$
of them. As long as $K \ll e^{TI(\xi_k)}$, the sample very likely contains none.
Without any paths near $\xi_k$, the estimator averages only typical weights and
returns roughly
\(
  \hat z_T \approx e^{kT\bar f}.
\)
For $k\neq0$, we have $\Lambda(k)>k\bar f$. Indeed, since $\Cc$ is a form
core, the supremum in \eqref{eq:rayleigh-scgf} may be taken over $H^1(\pi)$. The test function $\varphi=1$ then gives $\Lambda(k)\ge k\bar f$, and equality would make $1$ the principal eigenfunction, i.e.\ $kf\equiv\Lambda(k)$, which is impossible for nonconstant $f$. Hence, by \eqref{eq:scgf}, for $k\neq0$,
\[
  \frac{\hat z_T}{z_T(x)}\approx e^{-T(\Lambda(k)-k\bar f)}\to 0
  \quad\text{as } T\to\infty .
\]
To summarize, plain Monte Carlo fails because the paths that dominate $z_T$, those with $A_T\approx\xi_k$, are exponentially rare under the original dynamics $\P_x$.
\\[1ex]
\noindent\textbf{Importance sampling}  
 fixes this deficiency by simulating from a different path measure $\mathbb Q_x$ that produces the dominating paths often. It then multiplies each sample by the likelihood ratio $\mathrm{d}\P_x/\mathrm{d}\mathbb Q_x$, which keeps the estimator unbiased.
 The perfect choice would be the tilted measure, whose density with respect to $\P_x$ is $\mathrm{d}\mathbb Q_x/\mathrm{d}\P_x = e^{kTA_T}/z_T(x)$. Under it, every sample returns exactly $z_T(x)$, so the variance is zero. But this requires knowing $z_T(x)$ and  is therefore impracticable.
 
 For the diffusion \eqref{eq:sde}, changes of measure with finite relative entropy (Kull\-back--Leibler divergence) are realized by drift perturbations \cite{Follmer,Lehec}.
 We restrict ourselves to stationary drifts given by a vector field $\ba\in C^1(\R^d;\R^d)$, i.e.,
\begin{equation}\label{eq:controlled-sde}
\dd X^{\ba}_t=\big(-\nabla V(X^{\ba}_t)+2\ba(X^{\ba}_t)\big)\dd t+\sqrt{2\varepsilon}\dd W_t,\qquad X^{\ba}_0=x.
\end{equation}
Since the drift is locally Lipschitz, this equation has a unique maximal strong
solution, but in contrast to \eqref{eq:sde}, it may explode in finite time,
e.g., for $\ba=\nabla V$. For gradient fields, Lemma~\ref{lem:admissibility}
below gives a sufficient condition for nonexplosiveness. Under the assumption
that the solution is nonexplosive for every $x\in\R^d$, we denote by
$\mathbb P^\ba_x$ the law of $X^\ba$ on $\Omega$, and by $\E^\ba_x$ the
corresponding expectation. We will simulate the controlled process
$(X_t^\ba)_t$ from \eqref{eq:controlled-sde} instead of \eqref{eq:sde}. To
still obtain an unbiased estimator of $z_T(x)$, each simulated path is
reweighted by the likelihood ratio $\mathrm{d}\P_x/\mathrm{d}\P^\ba_x$, which
is determined in the following proposition, a consequence of Ruf's
criterion~\cite{Ruf2015} and Girsanov's theorem~\cite[Sec.~8.6]{Oksendal}.

\begin{proposition}\label{prop:girsanov}
Let Assumption~\ref{assume:potential} be fulfilled and assume that
$\ba\in C^1(\mathbb R^d;\mathbb R^d)$ is such that $X^\ba$ is nonexplosive for every $x \in \R^d$. For $T>0$, define on $\Omega$ the random variable
\begin{equation}\label{eq:ZT}
  Z_T^{\ba}:=\exp\Big(-\frac1\varepsilon\int_0^T \ba(X_t)\cdot\big(\mathrm{d}X_t+\nabla V(X_t)\dd t\big)
        +\frac1\varepsilon\int_0^T |\ba(X_t)|^2\dd t\Big).
\end{equation}
Then $\mathbb E^\ba_x[Z_T^{\ba}]=1$ and
\[
  \mathbb P_x|_{\mathcal F_T}=Z_T^{\ba}\,\mathbb P^\ba_x|_{\mathcal F_T},
  \quad\text{i.e.}\quad
  \mathbb E_x[F]=\mathbb E^\ba_x[F\,Z_T^{\ba}]
  \ \text{ for all $\mathcal F_T$-measurable } F\ge 0 .
\]
\end{proposition}

For convenience the proof is given in Appendix \ref{app:sec6}.
If $X=X^\ba$ is the strong solution of \eqref{eq:controlled-sde},
then $\dd X_t+\nabla V(X_t)\dd t=2\ba(X_t)\dd t+\sqrt{2\varepsilon}\dd W_t$,
and \eqref{eq:ZT} takes the  form
\[
  Z_T^{\ba}=\exp\Big(-\sqrt{\tfrac2\varepsilon}\int_0^T \ba(X^\ba_t)\cdot\dd W_t
               -\tfrac1\varepsilon\int_0^T|\ba(X^\ba_t)|^2\dd t\Big).
\]
Taking $F=e^{kTA_T(X^\ba)}$ in Proposition~\ref{prop:girsanov}, the estimator
\begin{equation}\label{eq:estimator}
  \hat z^\ba_T:=  e^{kTA_T(X^\ba)} \, Z_T^{\ba}
\end{equation}
is unbiased, i.e. $\mathbb E^\ba_x[\hat z^\ba_T]=z_T(x)$.

To determine the efficiency of estimators, we are interested in the variances of the estimators for different drifts. Let $\bar z_K$ be the average of $K$ independent copies of $\hat z^\ba_T$.
By independence and unbiasedness, we have
$\operatorname{Var}(\bar z_K)=\frac1K\operatorname{Var}(\hat z^\ba_T)
=\frac1K\big(\E^\ba_x[(\hat z^\ba_T)^2]-z_T(x)^2\big)$,
and we define the relative second moment
\begin{equation}\label{eq:relative-second-moment}
 R_T(\ba):=\frac{\E^\ba_x[(\hat z^\ba_T)^2]}{z_T(x)^2}.
\end{equation}
The relative variance becomes
\(
  \frac{\operatorname{Var}(\bar z_K)}{z_T(x)^2}
  =\frac{R_T(\ba)-1}{K}.
\) Hence a relative standard deviation of at most $\delta$ requires
\begin{equation} \label{ss}
  K\ \ge\ \delta^{-2}(R_T(\ba)-1)
\end{equation}
samples. As $z_T(x)$ does not depend on $\ba$, the quality of a drift is determined by the
second moment $\E^\ba_x[(\hat z^\ba_T)^2]$ alone.  Since both this second moment and $z_T(x)^2$ grow exponentially in $T$, we compare their exponential growth rates. Following \cite{DupuisWang}, we consider
\begin{equation*}
  \Gamma(\ba):=\limsup_{T\to\infty}\frac1T\log\E^\ba_x\big[(\hat z^\ba_T)^2\big].
\end{equation*}
Since $\hat z^\ba_T$ is unbiased, Jensen's inequality yields
$\E^\ba_x[(\hat z^\ba_T)^2]\ge z_T(x)^2$. By \eqref{eq:scgf}, we know  $\frac1T\log z_T(x)\to\Lambda$, so that
$\Gamma(\ba)\ge2\Lambda$ for every drift.
Further,
$$
\limsup_{T\to\infty}\frac1T \log R_T(\ba)
=
\limsup_{T\to\infty} \left\{\frac1T\log\E^\ba_x\big[(\hat z^\ba_T)^2\big]-\frac2T\log z_T(x) \right\}
=\Gamma(\ba)-2\Lambda ,
$$
implies that  the required sample size in \eqref{ss} grows like $e^{T(\Gamma(\ba)-2\Lambda)}$,
and only the \emph{excess} $\Gamma(\ba)-2\Lambda\ge0$ matters.
We call a field $\ba$ \emph{logarithmically efficient} if $\Gamma(\ba)=2\Lambda$. In this case $K$ grows
only subexponentially in $T$. For plain Monte Carlo the excess is
$\Lambda(2k)-2\Lambda\ge I(\xi_k)>0$ (Remark~\ref{rem:MC}).

The main result of this section, Theorem~\ref{thm:IS}, shows that for gradient fields $\ba=\varepsilon\nabla\log h$ the excess is controlled by the certificate
\[
  \Gamma(\ba)-2\Lambda\ \le\ 2\Big(\sup_{x\in\R^d}\cG\ba(x)-\Lambda\Big) \le 2(\gamma -\Lambda).
\]
The right-hand side is twice the gap of the certified bound
$\Lambda\le\gamma$ from Proposition~\ref{prop:certificate}. Thus every certificate
also provides an importance sampler: using $\ba$ as the control
in \eqref{eq:controlled-sde} gives an unbiased estimator of $z_T(x)$ with exponential growth rate of its relative second moment at most $2(\gamma-\Lambda)$.  A sharper certificate with a smaller gap therefore comes with a better guarantee for its sampler.

For a gradient field $\ba=\varepsilon\nabla\log h$ with $h\in C^2(\R^d)$, $h>0$, the controlled diffusion \eqref{eq:controlled-sde} is the Langevin diffusion with the effective potential
\begin{equation}\label{eq:effective-potential}
V^{\ba}:=V-2\varepsilon\log h,\qquad\nabla V^{\ba}=\nabla V-2\ba .
\end{equation}
The following identity expresses the estimator in terms of $\cG\ba$.
\begin{lemma}\label{lem:likelihood}
Let $h\in C^2(\R^d)$ with $h>0$, $\ba=\varepsilon\nabla\log h$, and suppose that $X^{\ba}$ is nonexplosive. Then, for every $T>0$,
\begin{equation}\label{eq:likelihood}
\hat z^{\ba}_T=\frac{h(x)}{h(X^{\ba}_T)}\exp\Big(\int_0^T\cG \ba(X^{\ba}_t)\dd t\Big).
\end{equation}
\end{lemma}

\begin{proof}
By It\^o's formula under \eqref{eq:controlled-sde}, using $\cL\log h=\cL h/h-\varepsilon^{-1}|\ba|^2$, $2\ba\cdot\nabla\log h=2\varepsilon^{-1}|\ba|^2$ and $\sqrt{2\varepsilon}\,\nabla\log h=\sqrt{2/\varepsilon}\,\ba$,
\[
\dd\log h(X^{\ba}_t)=\Big(\frac{\cL h}{h}+\frac{|\ba|^2}{\varepsilon}\Big)(X^{\ba}_t)\dd t+\sqrt{\frac2\varepsilon}\,\ba(X^{\ba}_t)\cdot\dd W_t .
\]
Solving for the stochastic integral and substituting into \eqref{eq:estimator} gives \[\hat z^{\ba}_T=\frac{h(x)}{h(X^{\ba}_T)}\exp\Big(\int_0^T\frac{\cL_kh}{h}(X^{\ba}_t)\dd t\Big),\] and Lemma~\ref{lem:supersolution} provides the assertion.
\qed\end{proof}

The following lemma gives growth conditions on $V^{\ba}$ and $h$ under which $X^{\ba}$ is nonexplosive and the factor $h(X^{\ba}_T)^{-1}$ in \eqref{eq:likelihood} has uniformly bounded second moments.

\begin{lemma}\label{lem:admissibility}
Let $h\in C^2(\R^d)$ with $h>0$ and $\ba=\varepsilon\nabla\log h$. Suppose for 
$V^{\ba}$ in \eqref{eq:effective-potential}
that $V^{\ba}(x)\to+\infty$ as $|x|\to\infty$ and that, for some $\alpha\in(0,1)$,
\begin{equation}\label{eq:admissibility}
\frac{1-\alpha}{\varepsilon}|\nabla V^{\ba}|^2-\Delta V^{\ba}
\to+\infty \text{ as } |x|\to\infty
,\quad \text{and} \quad
\sup_{x\in\R^d}h(x)^{-2}e^{-\alpha V^{\ba}(x)/\varepsilon}<\infty .
\end{equation}
Then $X^{\ba}$ is nonexplosive and $\sup_{T\ge0}\E^{\ba}_x[h(X^{\ba}_T)^{-2}]<\infty$ for every $x\in\R^d$.
\end{lemma}

\begin{proof}
Let $\cL^{\ba}:=-\nabla V^{\ba}\cdot\nabla+\varepsilon\Delta$ be the generator of $X^{\ba}$, and $\Psi:=e^{\alpha V^{\ba}/\varepsilon}$. A direct computation gives
\[
\frac{\cL^{\ba}\Psi}{\Psi}=-\alpha\Big(\frac{1-\alpha}\varepsilon|\nabla V^{\ba}|^2-\Delta V^{\ba}\Big),
\]
so that, by the first condition in \eqref{eq:admissibility}, there exist $c>0$ and $C_1<\infty$ with $\cL^{\ba}\Psi\le-c\Psi+C_1$ on $\R^d$. Let $\tau_n:=\inf\{t\ge0:|X^{\ba}_t|\ge n\}$. It\^o's formula for $e^{c(t\wedge\tau_n)}\Psi(X^{\ba}_{t\wedge\tau_n})$, whose stopped stochastic integral has zero mean, gives
\begin{equation}\label{eq:lyapunov-bound}
\E^{\ba}_x\big[e^{c(t\wedge\tau_n)}\Psi(X^{\ba}_{t\wedge\tau_n})\big]\le\Psi(x)+\frac{C_1}c(e^{ct}-1).
\end{equation}
Since $V^{\ba}\to\infty$, $\underline\Psi_n:=\inf_{|y|=n}\Psi(y)\to\infty$, and $\underline\Psi_n\P^{\ba}_x(\tau_n\le t)$ is bounded by the right-hand side of \eqref{eq:lyapunov-bound}; letting $n\to\infty$ proves nonexplosion. By Fatou's lemma, $\E^{\ba}_x[\Psi(X^{\ba}_t)]\le\Psi(x)+C_1/c$ for all $t\ge0$. By the second condition in \eqref{eq:admissibility}, we have $h^{-2}\le C\Psi$ for some $C<\infty$, so that
$\sup_{t\ge0}\E^{\ba}_x[h(X^{\ba}_t)^{-2}]\le C(\Psi(x)+C_1/c)<\infty$.
\qed\end{proof}

We call a gradient field $\ba=\varepsilon\nabla\log h$ \emph{admissible} if it satisfies the hypotheses of Lemma~\ref{lem:admissibility}.  By Lemma~\ref{lem:admissible} in Appendix~\ref{app:sec6}, a gradient field whose leading part at infinity is a homogeneous field $\bg=\nabla\psi_{2m}$ of degree $2m-1$ is admissible if $V_{2m}-2\psi_{2m}$ is positive definite. In particular, every rational gradient field $\bb/\theta^\ell$ with $\deg\bb\le2\ell+2m-2$, one below the degree cap of Proposition~\ref{prop:degree-cap}, is admissible. 

\begin{theorem}\label{thm:IS}
Let $\ba=\varepsilon\nabla\log h$ be admissible. Then, for every $x\in\R^d$, it holds
\begin{equation}\label{eq:IS-sandwich}
2\Lambda\le\Gamma(\ba)\le2\sup_{y\in\R^d}\cG \ba(y).
\end{equation}
The relative second moment satisfies
\begin{equation}\label{eq:IS-relative}
\limsup_{T\to\infty}\frac1T\log R_T(\ba)\le2\Big(\sup_{y\in\R^d}\cG \ba(y)-\Lambda\Big).
\end{equation}
\end{theorem}
\vspace{-5mm}
\begin{proof}
Let $\gamma:=\sup\cG\ba$, which we may assume finite. By
Lemma~\ref{lem:likelihood}, $(\hat z^{\ba}_T)^2\le h(x)^2e^{2\gamma T}
h(X^{\ba}_T)^{-2}$ pathwise. Taking expectations and applying
Lemma~\ref{lem:admissibility} gives $\E^{\ba}_x[(\hat z^{\ba}_T)^2]\le
C_xe^{2\gamma T}$ with $C_x:=h(x)^2\sup_T\E^{\ba}_x[h(X^{\ba}_T)^{-2}]<\infty$,
hence $\Gamma(\ba)\le2\gamma$. The lower bound was shown above. Finally, since
$\frac1T\log z_T(x)\to\Lambda$ by Theorem~\ref{thm:spectral}\,(ii), the left-hand
side of \eqref{eq:IS-relative} equals $\Gamma(\ba)-2\Lambda$, which is at most
$2(\gamma-\Lambda)$ by \eqref{eq:IS-sandwich}.
\qed\end{proof}

\begin{example}[Ornstein--Uhlenbeck process]\label{ex:OU-sampler}
For the setting in Example~\ref{ex:OU}, the controlled diffusion \eqref{eq:controlled-sde} with $\ba=\ba^\star=\varepsilon k$ has the drift $-x+2\varepsilon k$, that is, it is the Ornstein--Uhlenbeck process recentred at $2\varepsilon k=\Lambda'(k)$, the typical value of $A_T$ under the tilt.  The corresponding estimator is
\[
\hat z^{\ba^\star}_T=e^{\varepsilon k^2T}\,e^{k(x-X^{\ba^\star}_T)} ,
\]
whose only randomness is the terminal factor. \hfill $\diamond$
\end{example}
The following result is a direct consequence of \eqref{eq:IS-sandwich}.
\begin{corollary}\label{cor:log-efficiency}
Let $(\ba^{(n)})_{n\in\N}$ be admissible gradient fields such that 
\[\sup_x\cG \ba^{(n)}(x)\to\Lambda \qquad \text{as} \quad n\to\infty.
\] Then it holds $\Gamma(\ba^{(n)})\to2\Lambda$.
\end{corollary}

Corollary~\ref{cor:log-efficiency} applies only to admissible fields,
whereas \eqref{eq:hierarchy} does not enforce admissibility. The
following remark shows that a single linear constraint closes this gap
without affecting the results of Section~\ref{sec:SOS}.  
\begin{remark}\label{rem:admissible-hierarchy}
The fields computed from \eqref{eq:hierarchy} at the full degree
$2\ell+2m-1$ need not be admissible, so Corollary~\ref{cor:log-efficiency} does not apply to them directly. Admissibility can be enforced within the semidefinite framework by fixing $\delta\in(0,1)$ and adding the linear constraint
\[
  \bb_{2\ell+2m-1}=\tfrac{\eta}{2}\,|x|^{2\ell}\,\nabla V_{2m},
  \qquad \eta\in[0,1-\delta],
\]
with $\eta$ as an additional decision variable, where $\bb_{2\ell+2m-1}$
denotes the homogeneous part of $\bb$ of degree $2\ell+2m-1$. The results of Section~\ref{sec:SOS} remain true for this constrained problem.
Lemma~\ref{lem:monotone} holds because $\theta\bb$ has top part
$\tfrac{\eta}{2}|x|^{2(\ell+1)}\nabla V_{2m}$. Theorem~\ref{thm:convergence} holds because the field constructed in the proof
of Theorem~\ref{thm:completeness} satisfies the constraint: it is a convex
combination of a rational approximation of the cutoff exact field and the
anchor field $\mathbf a_c=\frac12\nabla V$ with weight $\eta$, which can be
taken in $(0,1-\delta]$, and the numerator of the first part has degree at most
$2\ell-1$, so that the homogeneous part of $b$ of degree $2\ell+2m-1$ comes from
the anchor alone and equals $\frac\eta2|x|^{2\ell}\nabla V_{2m}$. Moreover, every feasible field is admissible by Lemma~\ref{lem:admissible}, since $\psi_{2m}=\frac\eta2V_{2m}$, so that $V_{2m}-2\psi_{2m}=(1-\eta)V_{2m}$ is positive definite. Combined with Corollary~\ref{cor:log-efficiency}, the constrained hierarchy therefore yields logarithmically efficient samplers as $\ell\to\infty$. The fields with $\deg\bb\le2\ell+2m-2$ used in Section~\ref{subsec:dz} are those with $\eta=0$.
\hfill $\diamond$
\end{remark}

The preceding results in this section show that a stationary certificate field yields an importance sampler with a certified bound on the growth rate of its
relative second moment. The exact certificate field $\ba^\star$ also has a classical control interpretation as an optimal stationary feedback of an ergodic control problem.

\begin{remark}\label{rem:control}
The diffusion \eqref{eq:controlled-sde} with $\ba=\ba^\star$ is the optimally controlled diffusion of an ergodic control problem with optimal average reward $\Lambda$~\cite{ChetriteTouchetteVariational}. In our
parametrization, the associated Hamilton--Jacobi--Bellman equation for $\psi^\star$ from Theorem~\ref{thm:exact} reads
\[
  \varepsilon\Lambda
  = \cL\psi^\star+\varepsilon kf
  +\sup_{\alpha\in\R^d}\{2\alpha\cdot\nabla\psi^\star-|\alpha|^2\},
\]
with optimal feedback $\ba^\star=\nabla\psi^\star$. For a candidate potential $\psi$, the right-hand side evaluated at $\psi$ is $\varepsilon\cG(\nabla\psi)$,
so the certificate inequality $\cG(\nabla\psi)\le\gamma$ bounds the Bellman operator globally. Nonasymptotic bounds on importance-sampling efficiency in
terms of the deviation from the optimal control are given
in~\cite{HartmannRichter}. In contrast, Theorem~\ref{thm:IS} bounds the asymptotic growth rate of the relative second moment of the estimator associated with an admissible field by twice the certificate's optimality gap. Combined with a lower bound on $\Lambda$, this yields a computable bound without requiring knowledge of the optimal control.
\hfill $\diamond$
\end{remark}

\section{Numerical experiments}\label{sec:numerics}

In this section, we illustrate our certificates and samplers by three
examples serving different purposes:
\begin{itemize}
\item The asymmetric double well in Section~\ref{sec:double-well} illustrates how trajectory-based sampling methods fail to reach a metastable region favoured by the tilt, that is, by the exponential weight $e^{kTA_T}$ with $k>0$. It also shows how SOS-based importance sampling avoids this failure, since its drift is obtained by solving the SOS program~\eqref{eq:hierarchy}, without simulated trajectories.
\item The system of two interacting particles in Section~\ref{subsec:dz} tests the
SOS hierarchy quantitatively. The upper bounds on the SCGF decrease with the level,
and so do the bounds on $\Gamma(\ba)-2\Lambda$ and their estimates.
\item The twenty-dimensional example in Section~\ref{subsec:20d} shows how 
separability allows the certificates to be computed in high dimension.
\end{itemize}
In the one- and two-dimensional examples, reference values are computed by finite-difference discretizations with one Richardson step of the Schr\"odinger operator $\cH_k$ in \eqref{eq:schrodinger}, whose lowest eigenvalue is $\lambda_0(k)=-\Lambda(k)$. These references are accurate in low dimensions but come without error bounds. They serve only for comparison and enter no bound.

\subsection{Setup}\label{subsec:setup}
\noindent\textbf{Upper bounds.} The semidefinite programs are solved with
Clarabel (univariate) and MOSEK (bivariate) through JuMP.jl and
SumOfSquares.jl at default tolerances. The solver only proposes the
field. In the univariate examples (Sections~\ref{sec:double-well} and~\ref{subsec:20d}), we read the floating-point coefficients of $\bb$ as rational numbers, so that $\cG(\bb/\theta^\ell)\le\gamma$ on $\R$ is
the nonnegativity of one univariate polynomial with rational coefficients, which we decide by a Sturm sequence. By Proposition~\ref{prop:certificate}, this proves $\Lambda\le\gamma$. We report as $\overline{\Lambda}_\ell$ the smallest $\gamma \in 10^{-12}\mathbb{Z}$ that passes the test.
Throughout this section, $\overline{\Lambda}_\ell$ thus denotes the verified upper bound for the computed field of level~$\ell$, not the optimal value $\Lambda_\ell$ of~\eqref{eq:hierarchy}. In Section~\ref{subsec:dz}, we project the rounded field exactly onto the
curl-free subspace~\eqref{eq:curl}, raise $\gamma$ slightly above the solver value, compute a Gram matrix $G$ of $\Pi_\ell(\gamma,\mathbf b)$ whose smallest
eigenvalue is as large as possible, round it to rationals and project it
exactly onto the affine space $\{G:\ v^\top Gv=\Pi_\ell(\gamma,\mathbf b)\}$,
so that the identity holds coefficient by coefficient, and verify $G\succ0$
by an exact $LDL^\top$ factorization~\cite{PeyrlParrilo}. All fields used for sampling are gradient fields and admissible by Remark~\ref{rem:admissible-fields}, which we check on the exact coefficients. 

\noindent\textbf{Lower bounds.} For a compactly supported, continuous,
piecewise linear $\tilde\varphi$ with rational nodal values (piecewise bilinear
in Section~\ref{subsec:dz}, a product of univariate such functions in
Section~\ref{subsec:20d}), the Rayleigh quotient~\eqref{eq:rayleigh-scgf} with
$\varphi=\rho^{-1/2}\tilde\varphi$, written as in~\eqref{eq:quadratic_form},
gives a lower bound $\underline\Lambda\le\Lambda(k)$ that is evaluated exactly,
since $U_k$ is a polynomial. Since $C_c^\infty(\R^d)$ is a form core, these lower bounds converge to $\Lambda(k)$ as the mesh is refined and its
support enlarged. Together with $\overline\Lambda_\ell$, this yields $\underline\Lambda\le\Lambda(k)\le\overline\Lambda_\ell(k)$ and, by
Theorem~\ref{thm:IS}, $\Gamma(\ba)-2\Lambda\le2(\overline\Lambda_\ell-\underline\Lambda)$
for the field of level $\ell$.

\noindent\textbf{Sampling.} All samplers, including plain Monte Carlo
($\ba=\mathbf 0$) and cloning~\cite{GKP,LecomteTailleur}, use the
Euler--Maruyama scheme with the likelihood ratio of the Euler chain, so that
\eqref{eq:estimator} is unbiased for the discretized process, and are compared
at equal cost, i.e.\ the same number of paths (or clones) times time steps.
From two horizons $T_1<T_2$, we estimate $\Lambda$ by
$(\log\hat z_{T_2}-\log\hat z_{T_1})/(T_2-T_1)$, which removes the $T$-independent prefactor of $z_T(x)$, and $\Gamma(\ba)-2\Lambda$
analogously from $R_T(\ba)$, with $95\%$ bootstrap intervals over the simulated
paths. For plain Monte Carlo, $\Gamma(\mathbf 0)-2\Lambda=\Lambda(2k)-2\Lambda(k)$
is known from the reference values and serves as a check of the estimates.

\subsection{Asymmetric double well}\label{sec:double-well}
\begin{figure}[t]
\centering
\includegraphics[width=0.8\textwidth]{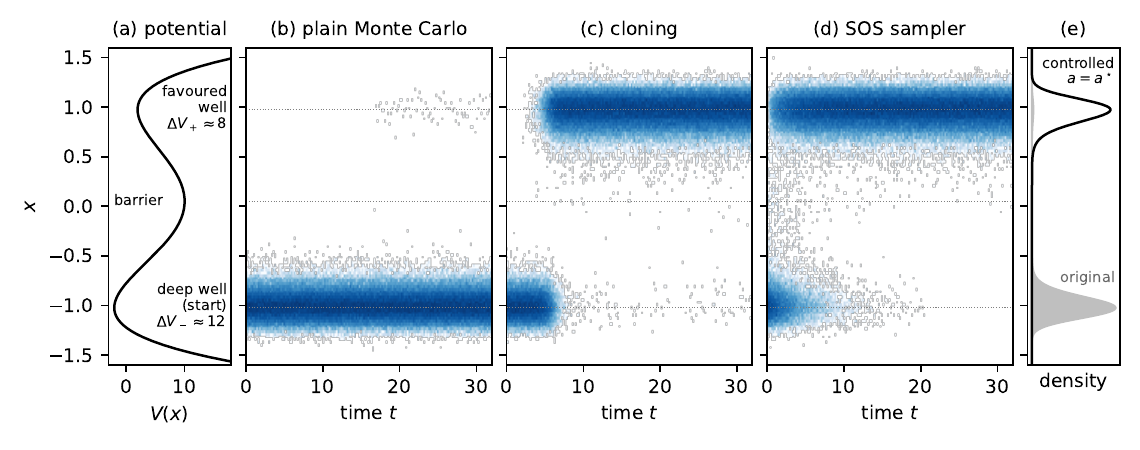}
\caption{Asymmetric double well, $\alpha=10$, $k=1$, $K=10^3$ particles started
in the deep well, one run. (a) Potential with barrier heights
$\Delta V_+\approx8$ and $\Delta V_-\approx12$. (b)--(d) Particle positions
over time for plain Monte Carlo, cloning and the SOS sampler. (e) Invariant
densities $\propto e^{-V/\varepsilon}$ of \eqref{eq:sde} and
$\propto(h^\star)^2e^{-V/\varepsilon}$ of \eqref{eq:controlled-sde} with
$\ba=\ba^\star$. Plain Monte Carlo stays in the deep well, and cloning moves
to the favoured well only after a single clone has crossed. The drift obtained by
solving the SOS program~\eqref{eq:hierarchy}
carries the particles across from the start, and the likelihood
ratio~\eqref{eq:likelihood} corrects for its deviation from the optimal drift.}
\label{fig:mechanism}
\end{figure}
We consider \eqref{eq:sde} with $d=1$, $\varepsilon=1$, $f(x)=x$ and
$V(x)=\alpha(x^2-1)^2+2x$, so that Assumption~\ref{assume:potential}
holds with $m=2$ and $\deg f=1\le4m-3$. The potential has a deep well
near $x_-\approx-1$ and a shallow well near $x_+\approx1$, with barrier
height $\Delta V_-\approx\alpha+2$ seen from the deep well, so that the invariant measure
$\pi$ is concentrated near $x_-$. For $k>0$, the tilt favours the shallow well, and the reference value of
$\log(\hs_k(x_+)/\hs_k(x_-))$ ranges from $5.5$ at $\alpha=4$ to $12.5$ at
$\alpha=12$.

Table~\ref{tab:asym} shows the lower bound $\underline\Lambda$ and the upper bounds $\overline\Lambda_6$ and $\overline\Lambda_0$. The relative gap between $\underline\Lambda$ and $\overline\Lambda_6$ decreases from about $0.7\%$ at $\alpha=4$ to below $0.05\%$ for $\alpha\ge10$, and each semidefinite program takes about $0.3$ seconds. By Theorem~\ref{thm:IS}, the field of level $6$ satisfies $\Gamma(\ba)-2\Lambda\le2(\overline\Lambda_6-\underline\Lambda)$, a bound computed before any sampling. It lies below the plain Monte Carlo value $\Lambda(2)-2\Lambda(1)$ for every $\alpha$ and exceeds the value of $\Gamma(\ba)-2\Lambda$ computed by finite differences by a factor $2.3$ to $6.2$. At the polynomial level $\ell=0$, which cannot be exact by Example~\ref{ex:nonpolynomial-double-well}, $\overline\Lambda_0$ exceeds $\underline\Lambda$ by $0.30$ at $\alpha=4$ and still by $1.6\cdot10^{-3}$ at $\alpha=12$, and the bound
$2(\overline\Lambda_0-\underline\Lambda)$ exceeds $\Lambda(2)-2\Lambda(1)$ for
every $\alpha$.

The certificate constrains the field only where $\cG\ba\le\gamma$ is tight, which leaves it essentially free in the deep well. This does not affect the bound on $\Gamma(\ba)-2\Lambda$, but it affects the constant $C_x$ in the proof of Theorem~\ref{thm:IS}. At $\alpha=12$, $h$ takes almost the same value in both wells, and its sampler
misses $\log z_T(x_-)$ at $T=32$ by $9.5$. We therefore add a second stage, in which we fix $\gamma$ at the numerical SDP objective value plus $10^{-2}$ and, among the fields of level $\ell$ with $\cG\ba\le\gamma$, maximize the
log-contrast $\log h(x_+)-\log h(x_-)=\varepsilon^{-1}\int_{x_-}^{x_+}\ba$,
which is linear in $\ba$ and hence again a semidefinite program. At $\alpha=12$, the second-stage field recovers $8.7$ of the reference contrast $12.5$, and its bound $2(\gamma-\underline\Lambda)$ on $\Gamma(\ba)-2\Lambda$ is at most $2.8\cdot10^{-2}$. At equal cost ($K=2000$, $\Delta t=10^{-3}$, $10$ runs), the second-stage
sampler has median error $0.03$--$0.12$ in $\log z_T(x_-)$ at $T=32$ for all
$\alpha$. Cloning estimates $\Lambda$ correctly up to $\alpha=8$, but at $\alpha=12$, $7$ of $10$ runs return $\Lambda\approx-1.00$ with small scatter instead of $0.96$.

\begin{table}[t]
\centering\small
\begin{tabular}{ccccccc}
\toprule
& & & & \multicolumn{2}{c}{$\overline\Lambda_\ell$} & \\
\cmidrule(lr){5-6}
$\alpha$ & $\Delta V_-$ & $\Lambda(1)$ & $\underline\Lambda$ & $\ell=6$ & $\ell=0$ & $2(\overline\Lambda_6-\underline\Lambda)$\\
\midrule
4  & 6.2  & $0.54984$ & $0.54984$ & $0.55370$ & $0.84499$ & $7.8\cdot10^{-3}$\\
6  & 8.1  & $0.83417$ & $0.83416$ & $0.83648$ & $0.91156$ & $4.7\cdot10^{-3}$\\
8  & 10.1 & $0.91958$ & $0.91957$ & $0.92087$ & $0.93743$ & $2.6\cdot10^{-3}$\\
10 & 12.1 & $0.94692$ & $0.94692$ & $0.94731$ & $0.95148$ & $7.6\cdot10^{-4}$\\
12 & 14.1 & $0.95872$ & $0.95871$ & $0.95908$ & $0.96034$ & $7.2\cdot10^{-4}$\\
\bottomrule
\end{tabular}
\caption{Asymmetric double well with $k=1$, one row per barrier height $\Delta V_-$.
Reference value $\Lambda(1)$, lower bound $\underline\Lambda$, upper bounds
$\overline\Lambda_\ell$, and the resulting bound
$2(\overline\Lambda_6-\underline\Lambda)$ on $\Gamma(\ba)-2\Lambda$ for the field
of level $6$ (Theorem~\ref{thm:IS}).}
\label{tab:asym}
\end{table}
\subsection{Two interacting particles}\label{subsec:dz}
We take the coupled Desai--Zwanzig model
\[
V(x)=\sum_{i=1}^2\tfrac14(x_i^2-1)^2+\tfrac\kappa4(x_1-x_2)^2,\quad
f(x)=\tfrac12(x_1+x_2),\qquad \varepsilon=\kappa=k=0.5,
\]
with reference value $\Lambda(0.5)=0.25136$ and lower bound
$\underline\Lambda=0.2513418$. We solve the full bivariate hierarchy \eqref{eq:hierarchy} over gradient fields with numerator degree $\deg\bb\le2\ell+2$, one below the cap of Proposition~\ref{prop:degree-cap}, so that every field is admissible by Lemma~\ref{lem:admissible} and Remark~\ref{rem:admissible-fields}. These
fields are the case $\eta=0$ of Remark~\ref{rem:admissible-hierarchy}. The
example tests Theorem~\ref{thm:IS} quantitatively.

Table~\ref{tab:dz} shows that the polynomial level $\ell=0$, and also
$\ell=1$, remain far from $\Lambda$, as anticipated by the degree cap,
whereas from $\ell=2$ on the rational levels close the gap by a factor $2.3$
to $2.7$ per level. In this example, multiplier exponents $N\le2$ change the
bounds only at the level of the solver tolerance, so we report $N=0$. The estimates of $\Gamma(\ba)-2\Lambda$ ($x=(0,0)$, $\Delta t=0.005$,
$K=2\cdot10^4$, $T_1=8$, $T_2=32$) lie below the bounds
$2(\overline\Lambda_\ell-\underline\Lambda)$ of Theorem~\ref{thm:IS} and
decrease with $\ell$ from $\ell=1$ on, consistent with
Corollary~\ref{cor:log-efficiency}. At $\ell=0,1$ the bounds nearly
coincide, and the SDP does not determine the field where
$\cG\ba\le\gamma$ is not tight. For plain Monte Carlo, the estimate $0.181$ matches the reference value
$\Lambda(2k)-2\Lambda(k)=0.180$, which confirms the estimation
procedure. At $T=32$, the estimated $(R_T(\ba)-1)^{1/2}$ is $18.2$ without control and $0.66$ at $\ell=5$, so that by \eqref{ss} plain Monte Carlo needs about $760$ times as many paths for the same relative accuracy, a factor that grows like $e^{0.18\,T}$.
\begin{table}[t]
\centering\small
\begin{tabular}{ccccc}
\toprule
& \multicolumn{2}{c}{certificate (SDP, before sampling)} & \multicolumn{2}{c}{sampler $\Gamma(\ba_\ell)-2\Lambda$} \\
\cmidrule(lr){2-3}\cmidrule(lr){4-5}
$\ell$ & $\overline{\Lambda}_\ell(0.5)$ & bound $2(\overline{\Lambda}_\ell-\underline{\Lambda})$ & reference & simulated \\
\midrule
\multicolumn{2}{l}{no control ($\ba=\mathbf{0}$)} & -- & 0.180 & 0.181 [0.153, 0.195] \\
\midrule
0 & 0.52930 & 0.556  & 0.117  & 0.115 [0.109, 0.121] \\
1 & 0.52876 & 0.555  & 0.120  & 0.117 [0.111, 0.123] \\
2 & 0.37164 & 0.241  & 0.043  & 0.043 [0.042, 0.044] \\
3 & 0.30105 & 0.0995 & 0.016  & 0.016 [0.016, 0.017] \\
4 & 0.26964 & 0.0366 & 0.0038 & 0.0046 [0.0040, 0.0050] \\
5 & 0.25942 & 0.0162 & 0.0010 & 0.0017 [0.0010, 0.0024] \\
\bottomrule
\end{tabular}
\caption{Two interacting particles, $\varepsilon=\kappa=k=0.5$. At each level~$\ell$, one SDP yields both a verified upper bound $\overline{\Lambda}_\ell$ on $\Lambda(0.5)=0.25136$ (lower bound $\underline{\Lambda}=0.2513418$) and an importance sampler with field $\ba_\ell$. The excess growth rate $\Gamma(\ba_\ell)-2\Lambda$ of the sampler (reference values and Monte Carlo estimates with $95\%$ confidence intervals) stays below the bound $2(\overline{\Lambda}_\ell-\underline{\Lambda})$ of Theorem~\ref{thm:IS}, which is computed before any sampling, and drops from $0.12$ at $\ell=0$ to $0.001$ at $\ell=5$, compared with $0.18$ without control ($\ba=\mathbf{0}$, plain Monte Carlo).}
\label{tab:dz}
\end{table}
\subsection{A separable benchmark in twenty dimensions}\label{subsec:20d}
We take the twenty-dimensional potential and initial point of the
importance-sampling benchmark~\cite{RiberaBorrellQuerRichterSchuette},
\[
V(x)=\sum_{i=1}^{20}\alpha_i(x_i^2-1)^2,\qquad\alpha_1=5,\quad
\alpha_i=\tfrac12\ (i\ge2),\qquad\varepsilon=1,
\]
with the time average of $f(x)=\frac1{20}\sum_ix_i$ in place of their
hitting-time functional, which couples the coordinates. Since $V$ and $f$ are sums of
univariate terms, we use separable gradient fields
$\ba(x)=(a_1(x_1),\dots,a_{20}(x_{20}))$ with $a_i=b_i/(1+x_i^2)^\ell$ and
$\deg b_i\le2\ell+3$, the coordinatewise analogue of \eqref{eq:rational-field}.
Then $\cG\ba(x)=\sum_i\cG_ia_i(x_i)$, so the certificate splits into one
univariate program per distinct coordinate, two in total, each solved in
under $0.1$ seconds and verified in exact arithmetic as in
Section~\ref{subsec:setup}. Reference values are computed from
one-dimensional finite differences.

At $k=4$, the bound of Theorem~\ref{thm:IS} on $\Gamma(\ba)-2\Lambda$ is $3.13$ at the polynomial level $\ell=0$, above the rate $\Lambda(2k)-2\Lambda(k)=1.24$ without control, whereas at $\ell=4$ it is $0.012$.
The reference values of $\Gamma(\ba)-2\Lambda$ lie below the bounds at all levels and fall from $0.300$ at $\ell=0$ to $0.0027$ at $\ell=4$.
Started at $x=(-1,\dots,-1)$ with $K=10^4$ paths and $\Delta t=0.002$, the estimated $(R_T(\ba)-1)^{1/2}$ without control grows from $0.47$ at $T=1$ to $59.6$ at $T=16$, where its estimate of $z_T$ is off by $87\%$, whereas for the level-$4$ sampler it stays between $1.2$ and $1.7$, and its estimate of $z_{16}$ is about $3\%$ low, consistent with the $O(\Delta t)$ bias of the Euler scheme; at $\Delta t=0.0005$, the error is $0.7\%$.


\section{Concluding Remarks}\label{sec:conclusion}
Using the null-Lagrangian identity~\eqref{eq:null-lagrangian}, we turned the Rayleigh--Ritz characterization of the SCGF into the pointwise variational principle $\Lambda(k)=\min_{\ba}\sup_{x}\cG\ba(x)$ over $C^1$ vector fields, see~\eqref{eq:supinf}. Its minimizer $\ba^\star$ from Theorem~\ref{thm:exact} is unique among fields of at most polynomial growth by~\eqref{eq:stability} and gives the optimal drift $-\nabla V+2\ba^\star$ in \eqref{eq:controlled-sde}. On gradient fields, the principle reduces to the Donsker--Varadhan characterization~\cite{DonskerVaradhanPNAS} (Lemma~\ref{lem:supersolution}).

Polynomial certificate fields have degree at most $2m-1$
(Proposition~\ref{prop:degree-cap}) and in general cannot attain $\Lambda(k)$
(Example~\ref{ex:nonpolynomial-double-well}). Rational fields with denominators $\theta^\ell$, the affine lift of Proposition~\ref{lem:lift} and
Reznick's uniform denominators (Proposition~\ref{thm:reznick}) yield the
semidefinite hierarchy~\eqref{eq:hierarchy}, whose optimal values are upper
bounds that decrease to $\Lambda(k)$, also over gradient fields
(Lemma~\ref{lem:monotone}, Theorem~\ref{thm:convergence}). Via~\eqref{eq:legendre},
the lower bounds on the rate function converge as well.

For every admissible gradient field, the growth rate of the relative second
moment of the associated estimator is at most twice the gap of the certified
bound (Theorem~\ref{thm:IS}). Bounds in terms of the deviation from the optimal
control (Remark~\ref{rem:control}) require the optimal control itself, whereas
this gap is bounded by computable quantities, a verified upper bound and a
trial function in~\eqref{eq:rayleigh-scgf}. With the linear constraint of
Remark~\ref{rem:admissible-hierarchy}, every field of the hierarchy is
admissible, and $\Gamma$ of the resulting samplers tends to $2\Lambda$ as
$\ell\to\infty$ (Corollary~\ref{cor:log-efficiency}). Since the drift comes from
convex optimization, it need not discover metastable regions.

In the experiments, the relative gap between the lower and upper bounds for the
asymmetric double well decreases from $0.7\%$ to below $0.05\%$
(Table~\ref{tab:asym}), and the SOS sampler stays accurate where cloning locks
onto the wrong well. For two interacting particles, the gap shrinks by a
factor of about $2.5$ per level, with estimates of $\Gamma(\ba)-2\Lambda$ below
their bounds (Table~\ref{tab:dz}). In twenty dimensions, separability reduces the
certificate to two verified univariate programs, each solved in under $0.1$
seconds (Section~\ref{subsec:20d}).

Open directions include exact verification in higher dimensions, explicit finite-time constants for the samplers, the rate of convergence of the hierarchy, which Theorem~\ref{thm:completeness} does not quantify, and scaling to mean-field
models through symmetry and sparsity. Since the supersolution form of
Lemma~\ref{lem:supersolution} and the likelihood identity of
Lemma~\ref{lem:likelihood} do not use reversibility, an extension to
nonreversible dynamics also seems possible.

\medskip
\noindent\textbf{Acknowledgement.}
SC acknowledges
funding by the Bundesministerium für Forschung, Technologie und Raumfahrt (BMFTR), Kennzeichen 05M26KTA,
and GS acknowledges funding as CNRS Fellows Ambassador (2026-2028).

\medskip
\noindent\textbf{Statements and Declarations}

\noindent\textbf{Competing interests.}
The authors declare no competing interests.

\noindent\textbf{Data and code availability.}
No external datasets were used in this study.
The code for reproducing all numerical experiments
and exact verifications is available at
\url{https://github.com/spchhatoi/rational-sos-large-deviations}.

\bibliographystyle{spmpsci}
\bibliography{references}
\appendix


\section{Proofs of Section~\ref{sec:setting}}\label{app:spectral}\label{appa}

\begin{lemma}\label{lem:gradV}
Under Assumption \ref{assume:potential} there exist $c_3>0$ and $c_4\ge0$ such that
\begin{equation}\label{eq:gradV-lower}
    |\nabla V(x)|^2 \ \ge\ c_3|x|^{4m-2}-c_4 \qquad \text{for all} \quad x\in\R^d .
\end{equation}
\end{lemma}

\begin{proof}
Let $V_{2m}$ denote the leading homogeneous part of $V$ such that $V(x)=V_{2m}(x)+R(x),
\;
\deg R\leq 2m-1$. Setting $x = t \omega$, $t \ge 0$, $\omega\in {\mathbb S}^{d-1}$, dividing
\eqref{eq:V_coercive} by $t^{2m}$, and letting $t\to\infty$ gives
$V_{2m}(\omega)\ge c_1>0$. Thus, $V_{2m}$ is positive definite.
By Euler's identity for homogeneous polynomials,
\begin{align}
2mV_{2m}(x)=x\cdot\nabla V_{2m}(x),\quad
2mV_{2m}(\omega)
= \omega\cdot\nabla V_{2m}(\omega),
\end{align}
it follows  $\nabla V_{2m}(\omega)\neq0$ for every
$\omega\in {\mathbb S}^{d-1}$. 
Since $\nabla V_{2m}$ is homogeneous of degree $2m-1$, we obtain
\(
|\nabla V_{2m}(x)|^2=
|x|^{4m-2}|\nabla V_{2m}(\omega)|^2
\ge
c|x|^{4m-2}
\qquad\forall x\in\mathbb R^d \setminus \{0\}
\) where $c:=\min_{\omega\in {\mathbb S}^{d-1}}
|\nabla V_{2m}(\omega)|^2>0$.
Moreover, 
\(
|\nabla V|^2-|\nabla V_{2m}|^2 = |\nabla V_{2m} + \nabla R|^2 - |\nabla V_{2m}|^2 = 2 \nabla R\cdot\nabla V_{2m} + |\nabla R|^2.
\)
Hence the polynomial $|\nabla V|^2-|\nabla V_{2m}|^2$ is of degree at most $4m-3$ and can be upper bounded by $C(1+|x|^{4m-3})$ for some constant $C>0$: 
\[
\left| \, |\nabla V(x)|^2 - |\nabla V_{2m}(x)|^2 \right|
\le C(1+|x|^{4m-3}).
\]
Thus, for some $C\ge 0$,
\(
\, |\nabla V(x)|^2
\ge c|x|^{4m-2}-C(1+|x|^{4m-3}).
\)
Absorbing the lower-order term into the leading term yields constants
$c_3>0$ and $c_4\ge0$ such that
\(
|\nabla V(x)|^2\ge c_3|x|^{4m-2}-c_4,
\)
as claimed. 
\qed\end{proof}

\noindent
\textbf{Proof of Proposition~\ref{prop:global_solvability}.}
The function $\Psi:=V+c_2+1$ satisfies $\Psi\ge1$ and, by \eqref{eq:V_coercive},
$\Psi(x)\to\infty$ as $|x|\to\infty$.
By Lemma~\ref{lem:gradV} in Appendix \ref{appa} and $\deg(\Delta V)\le 2m-2$, the differential operator $\cL\coloneqq-\nabla V\cdot\nabla+\varepsilon\Delta$ satisfies
$\cL\Psi=-|\nabla V|^2+\varepsilon\Delta V
\le -c_3|x|^{4m-2}+C(1+|x|^{2m-2})\to-\infty$,
so $\cL\Psi\le C'\Psi$ on $\R^d$ for some $C'\ge1$.
Hence $\Psi$ is a nonnegative function in $C^2(\R^d)$, it is radially
unbounded in the sense that $\inf_{|x|>R}\Psi(x)\to\infty$ as $R\to\infty$,
and it satisfies $\cL\Psi\le C'\Psi$ on $\R^d$. Thus $\Psi$ is a Lyapunov
function in the sense of \cite[Theorem~3.5]{Khasminskii}, so the solution does
not explode in finite time, and the assertion follows.
\qed

\vspace{-0.5cm}
\section{Proofs of Section~\ref{sec:tilted}}\label{app:forms}
\begin{lemma}\label{lem:core}
The form $\varphi\mapsto\varepsilon\int_{\R^d}|\nabla\varphi|^2\dd\pi$ with
domain $\Hone$ is closed and nonnegative, and $\Cc$ is a form core for it. In particular, it is the closure $\bar\cE_0$ of the form $\cE_0$ in \eqref{eq:form} with $k=0$.
\end{lemma}

\begin{proof}
The form norm of $\cE_0$ is equivalent to the norm of $\Hone$, which is complete, so $\cE_0$ is closed. For density, let $\chi\in\Cc$ with $0\le\chi\le1$, $\chi=1$ on $\{|x|\le1\}$ and $\chi=0$ on $\{|x|\ge2\}$, and for $\varphi\in\Hone$ set $\varphi_R:=\chi(\cdot/R)\varphi$. By dominated convergence, $\varphi_R\to\varphi$ in $\Ltwo$ and $\chi(\cdot/R)\nabla\varphi\to\nabla\varphi$ in $L^2(\pi;\R^d)$. Moreover, $\nabla\chi(\cdot/R)$ is supported in $\{R\le|x|\le2R\}$ and bounded by $\|\nabla\chi\|_\infty/R$, so $\|\varphi\nabla\chi(\cdot/R)\|_{L^2(\pi)}\to0$. Hence $\varphi_R\to\varphi$ in $\Hone$. Since $\varphi_R$ is supported in a ball, on which $\rho$ is bounded above and below by positive constants, mollification gives $\varphi_{n,R}\in\Cc$ with $\varphi_{n,R}\to\varphi_R$ in $\Hone$, and a diagonal argument concludes.
\qed\end{proof}

\noindent
\textbf{Proof of Proposition~\ref{lem4}.}
For $\varphi\in\Cc$, let $\tilde\varphi:=\mathcal U\varphi$. Since $\nabla\varphi=\rho^{-1/2}(\nabla\tilde\varphi+\frac1{2\varepsilon}\tilde\varphi\nabla V)$,  integration by parts gives
\begin{equation}\label{eq:quadratic_form}
\cE_k[\varphi]=\int_{\R^d}\big(\varepsilon|\nabla\tilde\varphi|^2+U_k\tilde\varphi^2\big)\dd x.
\end{equation}
Since $\deg f\le4m-3$ and by the proof of Lemma~\ref{lem:gradV} further $\deg\Delta V\le2m-2$,
the leading homogeneous part of $U_k$ is the positive definite homogeneous polynomial $\frac1{4\varepsilon}|\nabla V_{2m}|^2$ of degree $4m-2$, where $V_{2m}$ is again the leading homogeneous part of $V$. Hence, with $w(x):=1+|x|^{4m-2}$, there are constants $c_k>0$ and $C_k\ge0$ such that
\begin{equation}\label{eq:Uk-bounds}
c_kw-C_k\le U_k\le C_kw.
\end{equation}
With $\mathcal B[\varphi]:=\int(\varepsilon|\nabla\tilde\varphi|^2+w\tilde\varphi^2)\dd x$,  \eqref{eq:Uk-bounds} implies
\[
\min\{1,c_k\}\,\mathcal B[\varphi]\le\cE_k[\varphi]+C_k\|\varphi\|^2_{\Ltwo}\le\max\{1,2C_k\}\,\mathcal B[\varphi].
\]
 In particular, we get the  boundedness from below $\cE_k[\varphi] \ge -C_k\| \varphi\|_{L^2(\pi)}^2$.
 Moreover, we conclude that the form norms of $\cE_k$ and $\cE_0$ are both equivalent to $\mathcal B^{1/2}$ on $\Cc$, and hence to each other. By Lemma~\ref{lem:core}, the completion of $\Cc$ in the $\cE_0$-form norm is $\Hone$. Therefore $\cE_k$ is closable, its closure has also form domain $\Hone$, and $\Cc$ is a form core.
 \qed
\hspace{0.2cm}

\noindent \textbf{Proof of Theorem~\ref{thm:spectral}.}
\emph{(i)} The transformation $\mathcal U$ is isometric, since $\|\mathcal U\varphi\|_{L^2(\R^d)}=\|\varphi\|_{\Ltwo}$, and surjective with inverse $\psi\mapsto\rho^{-1/2}\psi$; hence $\mathcal U$ is unitary. By \eqref{eq:quadratic_form}, it transforms the form $\cE_k$ into the form of the Schr\"odinger operator $\cH_k$ in \eqref{eq:schrodinger} on $L^2(\R^d)$.
Consequently, $-\cL_k=\mathcal U^{-1}\cH_k\,\mathcal U$, that is, $-\cL_k$ is unitarily equivalent to $\cH_k$.
 
By \eqref{eq:Uk-bounds}, we know that $U_k\ge c_kw-C_k$ with $w(x)=1+|x|^{4m-2}$, and hence $U_k(x)\to+\infty$ as $|x|\to\infty$. Therefore $\cH_k$ has compact resolvent \cite[Thm.~XIII.67]{ReedSimon4}. Compactness is preserved under unitary equivalence, since $(-\cL_k-z)^{-1}=\mathcal U^{-1}(\cH_k-z)^{-1}\mathcal U$ for $z$ in the resolvent set, so that $-\cL_k$ also has compact resolvent. The spectral theorem for self-adjoint operators with compact resolvent yields that the spectrum of $-\cL_k$ consists of eigenvalues of finite multiplicity, which accumulate only at $+\infty$; they coincide with the eigenvalues of $\cH_k$.
 
Moreover, since $U_k$ is continuous, bounded from below and tends to $+\infty$, the lowest eigenvalue of $\cH_k$ is simple, and its eigenfunction $\tilde\hs_k$ can be chosen strictly positive \cite[Thm.~XIII.47]{ReedSimon4}. We normalize $\|\tilde\hs_k\|_{L^2(\R^d)}=1$. Since $U_k$ is a polynomial, $\tilde\hs_k$ is smooth by elliptic regularity. Transporting this eigenfunction back through the ground-state transformation, $\hs_k=\mathcal U^{-1}\tilde\hs_k$ is smooth and strictly positive, satisfies $\|\hs_k\|_{\Ltwo}=1$, and spans the eigenspace of $-\cL_k$ for $\lambda_0(k)$. This proves (i).
 
Finally, since $U_k$ is continuous and bounded from below, the Feynman--Kac formula identifies $\E_x[\exp(k\int_0^tf(X_s)\dd s)g(X_t)]$ with $(e^{t\cL_k}g)(x)$ on $\Ltwo$ \cite[Thm.~X.68]{ReedSimon2}.

\emph{(ii)} Let $(r_n)_{n\ge0}$ be an orthonormal eigenbasis of $-\cL_k$ with $r_0=\hs_k$. For the stationary initial law,  $\E_\pi[\exp(k\int_0^Tf(X_t)\dd t)]=\langle1,e^{T\cL_k}1\rangle_{\Ltwo}=\sum_ne^{-\lambda_n(k)T}\langle1,r_n\rangle^2$, which lies between $e^{-\lambda_0(k)T}\langle1,r_0\rangle^2$ and $e^{-\lambda_0(k)T}$ by Parseval. Since $\langle1,r_0\rangle>0$, the growth rate is $-\lambda_0(k)$. The extension to every fixed initial condition $x\in\R^d$
follows from \cite[Thm.~3 and Prop.~3]{FerreRoussetStoltz},
whose hypotheses are satisfied by Lemma~\ref{lem:gradV} and
$\deg f\le 4m-3$. 

\emph{(iii)} By \eqref{eq:Uk-bounds} for $k=0$ and $|f|\le C(1+|x|^{4m-3})$, for every $\delta>0$ there is $C_\delta$ with $|f|\le\delta(U_0+C_0)+C_\delta$. By \eqref{eq:quadratic_form} with $k=0$, this gives 
\[\left|\int f\varphi^2\dd\pi\right|
\le
\delta\left(\cE_0[\varphi]+C_0\|\varphi\|^2_{\Ltwo}\right)+C_\delta\|\varphi\|^2_{\Ltwo},
\] so that $f$ is infinitesimally form-bounded with respect to $\cE_0$. Therefore $\{\cE_k\}_{k\in\mathbb C}$ is a holomorphic family of forms of type (a) with constant domain, and the associated operators form a holomorphic family of type (B) \cite[Ch.~VII, \S4]{Kato}. Since $\lambda_0(k)$ is a simple isolated eigenvalue for real $k$, it is real-analytic in $k$ \cite[Ch.~VII, \S4]{Kato}, and so is $\Lambda=-\lambda_0$. \qed

\vspace{-0.5cm}


\section{Additions to Section~\ref{sec:SOS}}\label{app:sos}

Since $\theta^N\widehat\Pi_\ell(\gamma,\bb)$ is homogeneous of
degree two in $(y,z)$, and neither the lowest nor the highest parts of a
sum of squares can cancel, every square in a decomposition has the form
$\bigl(y\,r(x)+\sum_{i=1}^d z_i s_i(x)\bigr)^2$. Comparing the
coefficients of $y^2$ and $z_i^2$, which are $\theta^N A_\ell(\gamma,\bb)$
and $\varepsilon\theta^N$, gives $\deg r\le D:=N+2\ell+2m-1$ and
$\deg s_i\le N$. It therefore suffices to use the monomial vector
\begin{equation}\label{eq:monomials}
  v := \bigl(y\,[x]_D,\; z_1[x]_N,\;\dots,\; z_d[x]_N\bigr),
\end{equation}
where $[x]_n$ collects the monomials in $x$ of degree at most $n$.
Consequently, for fixed $\ell$ and $N$, the condition
$\theta^N\widehat\Pi_\ell(\gamma,\bb)\in\Sigma[x,y,z]$ is an LMI in the
joint variables $(\gamma,\bb,G)$, with a Gram matrix $G$ of size
$\binom{d+D}{d}+d\binom{d+N}{d}$.

We first show on the asymmetric double well of Section~\ref{sec:double-well} that
the exact certificate field is not a polynomial, so that rational fields are
needed.

\begin{example}
\label{ex:nonpolynomial-double-well}
Let $d=1$, $V(x)=\alpha(x^2-1)^2+2x$ with $\alpha>0$, $f(x)=x$, and
$k\ne0$. Then the exact certificate field
$\ba^\star$ from Theorem~\ref{thm:exact} is not a polynomial. Indeed, $\cG\ba^\star\equiv\Lambda(k)$, where
\[
\cG\ba = kx + \ba' + \varepsilon^{-1}\ba\,(\ba-V'),
\qquad V' = 4\alpha x^3-4\alpha x+2,
\qquad V'' = 12\alpha x^2-4\alpha .
\]
By the degree cap (Proposition~\ref{prop:degree-cap}), a polynomial
$\ba^\star$ would have degree at most three. For $\ba=0$, we have $\cG\ba=kx$.
If $\ba$ is nonzero and has degree $j\le2$, then $-\ba V'/\varepsilon$ is the
unique term of highest degree $j+3$, so $\cG\ba$ cannot be constant.

If $\ba$ is cubic with leading coefficient $c$, the coefficient of $x^6$
in $\cG\ba$ is $c(c-4\alpha)/\varepsilon$, so constancy requires
$c=4\alpha$. Writing $\ba=V'+r$ with $\deg r\le2$ gives
\[
\cG\ba = kx + V'' + r' + \varepsilon^{-1}\bigl(V'r + r^2\bigr).
\]
If $r\ne0$, the term $V'r/\varepsilon$ has degree $3+\deg r$, which is strictly
larger than the degrees of $r^2$, $V''$, $r'$ and $kx$, so $\cG\ba$ is not
constant. If $r=0$, then $\cG\ba = kx + 12\alpha x^2 - 4\alpha$, which is not
constant. Hence $\ba^\star\notin\R[x]_{\le3}$, the space of polynomials of degree
at most $3$. Let $\mu^\star$ be the measure with
$\mathrm d\mu^\star=(h^\star)^2\,\mathrm d\pi$. By Lemma~\ref{lem:eigen-growth},
$(h^\star)^2\rho$ decays faster than any polynomial, so
$\R[x]_{\le3}\subset L^2(\mu^\star)$, and $\R[x]_{\le3}$ is closed since it is
finite-dimensional. Since $\mu^\star$ has a positive density and $\ba^\star$ is
continuous, the distance $\delta$ of $\ba^\star$ to $\R[x]_{\le3}$ in
$L^2(\mu^\star)$ is positive. By Proposition~\ref{prop:degree-cap}, every
polynomial field with $\sup\cG\ba<\infty$ lies in $\R[x]_{\le3}$,
so~\eqref{eq:stability} gives $\sup\cG\ba\ge\Lambda(k)+\delta^2/\varepsilon$.
Hence the best polynomial bound is strictly larger than $\Lambda(k)$ (see also
Table~\ref{tab:asym}). \hfill $\diamond$
\end{example}

\noindent\textbf{Proof of the hierarchy theorems.}
We prove Theorem~\ref{thm:completeness} by approximating the exact certificate field
$\ba^\star$ from Theorem~\ref{thm:exact} by rational gradient fields that satisfy the strict
margin \eqref{eq:completeness-margin}. The construction has three ingredients: growth estimates for $\log \hs$ (Lemma~\ref{lem:eigen-growth}), a cutoff of the exact certificate field  (Lemma~\ref{lem:cutoff}), and a rational approximation of the resulting compactly supported potential (Lemma~\ref{lem:rational-approx}).

\begin{lemma}\label{lem:eigen-growth}
Suppose that Assumption~\ref{assume:potential} holds and
$\deg f\le 4m-3$. Then $\log\hs(x)=o(|x|^{2m})$ as $|x|\to\infty$,
and there exists $C>0$ such that
$|\nabla\log\hs(x)|\le C(1+|x|)^{2m-1}$ for every $x\in\R^d$.
\end{lemma}
\begin{proof}Let $\tilde h^\star:=\mathcal U h^\star$.
By Theorem~\ref{thm:spectral}, $\tilde\hs$ is smooth, strictly positive,
belongs to $L^2(\R^d)$, and satisfies
\begin{equation}\label{eq:ground-state}
  (\cH_k+\Lambda)\tilde\hs
  =-\varepsilon\Delta\tilde\hs+(U_k+\Lambda)\tilde\hs=0.
\end{equation}
Since $U_k\to+\infty$, $\tilde\hs$ is subharmonic outside a large ball.
For sufficiently large $|x|$, the mean-value and Cauchy--Schwarz
inequalities give
$\tilde\hs(x)\le |B_1|^{-1/2}\|\tilde\hs\|_{L^2(B_1(x))}\to0$.

For $\alpha>0$, set $g_\alpha:=e^{-\alpha V/\varepsilon}$. Then
\[
  \frac{(\cH_k+\Lambda)g_\alpha}{g_\alpha}
  =\frac{1/4-\alpha^2}{\varepsilon}|\nabla V|^2
   +\left(\alpha-\frac12\right)\Delta V-kf+\Lambda.
\]
By Lemma~\ref{lem:gradV}, $|\nabla V|^2\ge c_3|x|^{4m-2}-c_4$,
while $\deg\Delta V\le2m-2$ and $\deg f\le4m-3$. Thus, for any
$\beta\in(0,\frac12)$, the functions $g_{\alpha_-}$ and
$g_{\alpha_+}$, with $\alpha_\pm=\frac12\pm\beta$, are respectively
a supersolution and a subsolution of \eqref{eq:ground-state} outside
a ball $B_{R_\beta}$ on whose exterior $U_k+\Lambda>0$.

Choose $c_\beta,C_\beta>0$ so that
$c_\beta g_{\alpha_+}\le\tilde\hs\le C_\beta g_{\alpha_-}$ on
$\partial B_{R_\beta}$. Since $\tilde\hs$ and $g_{\alpha_\pm}$ tend
to zero at infinity, the maximum principle extends both inequalities
to the exterior of the ball. Multiplying by $\rho^{-1/2}$ and absorbing $Z^{1/2}$ into the constants
gives $c_\beta e^{-\beta V/\varepsilon}\le\hs\le
C_\beta e^{\beta V/\varepsilon}$ there. Hence
$\varepsilon|\log\hs|\le\beta V+C'_\beta$ for large $|x|$.
Since $V(x)=O(|x|^{2m})$ and $\beta$ can be arbitrarily small,
$\log\hs(x)=o(|x|^{2m})$.

To estimate the gradient, write $\Delta\tilde\hs=Q\tilde\hs$, where
$Q:=(U_k+\Lambda)/\varepsilon$ and
$|Q(y)|\le C(1+|y|)^{4m-2}$. For each $x$, let
$\delta_x:=(1+|x|)^{-(2m-1)}$ and set
$u_x(z):=\tilde\hs(x+\delta_x z)$ on $B_5$. Then
$\Delta u_x=\widetilde Q_xu_x$, where
$\widetilde Q_x(z):=\delta_x^2 Q(x+\delta_x z)$ is uniformly
bounded on $B_5$, independently of $x$. The interior gradient
estimate and Harnack's inequality
\cite[Thms.~3.9 and~8.20]{GilbargTrudinger} give
\[
  |\nabla u_x(0)|
  \le C\bigl(\sup_{B_1}u_x+\sup_{B_1}|\Delta u_x|\bigr)
  \le C\sup_{B_1}u_x
  \le C u_x(0).
\]
Rescaling gives $|\nabla\log\tilde\hs(x)|\le C\delta_x^{-1}$.
The result follows from
$\nabla\log\hs=\nabla\log\tilde\hs+\nabla V/(2\varepsilon)$ and
$|\nabla V(x)|\le C(1+|x|)^{2m-1}$.
\qed\end{proof}
The next lemma shows that the excess of $\cG\hat \ba_R$ above $\Lambda$ becomes uniformly small after division by $\theta^{2m-1}$.
\begin{lemma}\label{lem:cutoff}
Suppose that Assumption~\ref{assume:potential} holds and $\deg f\le4m-3$. Let
$\chi\in C_c^\infty(\R^d)$ with $0\le\chi\le1$, $\chi=1$ on $B_1$ and $\chi=0$ outside
$B_2$, and set $\chi_R:=\chi(\cdot/R)$, $\psi_R:=\chi_R\psi^\star\in C_c^\infty(\R^d)$ and
$\hat\ba_R:=\nabla\psi_R$. Then
\begin{equation}\label{eq:cutoff}
  \cG\hat\ba_R\le\Lambda+\kappa_R\,\theta^{2m-1}\quad\text{on }\R^d,\qquad
  \kappa_R:=\sup_{x\in\R^d}\frac{\big(\cG\hat\ba_R(x)-\Lambda\big)_+}{\theta(x)^{2m-1}}
  \xrightarrow[R\to\infty]{}0 .
\end{equation}
\end{lemma}

\begin{proof}
On $B_R$, $\hat\ba_R=\ba^\star$, so $\cG\hat\ba_R=\Lambda$ by \eqref{eq:exact}.
Outside $B_{2R}$, $\hat\ba_R=0$ and $\cG\hat\ba_R-\Lambda=kf-\Lambda$. Since
$\deg f\le4m-3<4m-2$,
$\sup_{|x|\ge2R}|kf-\Lambda|/\theta^{2m-1}\to0$.

On the annulus $A_R:=\{R\le|x|\le2R\}$, write $\hat\ba_R=\chi_R\ba^\star+\psi^\star\nabla\chi_R$.
Expanding \eqref{eq:G} and using $\cG\ba^\star=\Lambda$, that is,
$\operatorname{div}\ba^\star-\frac1\varepsilon\nabla V\cdot\ba^\star
=\Lambda-kf-\frac1\varepsilon|\ba^\star|^2$, gives
\[
\begin{aligned}
  \cG\hat\ba_R-\Lambda
  ={}&(1-\chi_R)(kf-\Lambda)-\frac{\chi_R-\chi_R^2}{\varepsilon}|\ba^\star|^2
   +2\ba^\star\cdot\nabla\chi_R
   -\psi^\star\Big(\frac1\varepsilon\nabla V\cdot\nabla\chi_R-\Delta\chi_R\Big)\\
  &+\frac{2\chi_R\psi^\star}{\varepsilon}\,\ba^\star\cdot\nabla\chi_R
   +\frac{(\psi^\star)^2}{\varepsilon}|\nabla\chi_R|^2 .
\end{aligned}
\]
The second term is nonpositive, since $0\le\chi_R\le1$. On $A_R$, we have
$|\nabla\chi_R|=O(R^{-1})$ and $|\Delta\chi_R|=O(R^{-2})$, while
Lemma~\ref{lem:eigen-growth} gives $\sup_{A_R}|\psi^\star|=o(R^{2m})$ and
$\sup_{A_R}|\ba^\star|=O(R^{2m-1})$. Moreover $|\nabla V|=O(R^{2m-1})$ and
$|f|=O(R^{4m-3})$ there. Hence each remaining term is $o(R^{4m-2})$ uniformly on
$A_R$, while $\theta^{2m-1}\ge R^{4m-2}$ on $A_R$. Together with the two other regions,
this gives $\kappa_R\to0$.
\qed\end{proof}
The little-$o$ estimate for $\psi^\star$ is essential here: it makes the cutoff terms involving $\psi^\star\,\nabla V\cdot\nabla\chi_R$ and
$(\psi^\star)^2|\nabla\chi_R|^2$ negligible relative to $\theta^{2m-1}$.

The cutoff potential $\psi_R$ is smooth and compactly supported, but is generally not rational. We therefore establish a rational approximation result in the uniform $C^2$ norm. This controls both the gradient of the potential and the divergence of the associated field, which are the derivatives appearing in $\cG$.

\begin{lemma}
\label{lem:rational-approx}
For every
$\Phi\in C_c^\infty(\R^d)$, there exist $\ell_j\in\N_0$ and
$q_j\in\R[x]$ with $\deg q_j\le2\ell_j$ such that
\[
  \left\|\frac{q_j}{\theta^{\ell_j}}-\Phi
  \right\|_{C^2(\R^d)}\longrightarrow0.
\]
\end{lemma}

\begin{proof}
The inverse stereographic projection
\[
  \varsigma(x):=
  \left(\frac{2x}{\theta(x)},
        \frac{|x|^2-1}{\theta(x)}\right)
\]
maps $\R^d$ onto $S^d\setminus\{e_{d+1}\}$, where $e_{d+1}$ is the north pole.
Since $\Phi$ has compact support, the function
$\Phi\circ\varsigma^{-1}$ vanishes near $e_{d+1}$ and therefore extends
smoothly to $S^d$. Choose a smooth compactly supported extension
$\Phi_e$ to $\R^{d+1}$.

There are polynomials $P_j$ such that
\(
  \|P_j-\Phi_e\|_{C^2(\overline B_2)}\longrightarrow0.
\)
Indeed, Gaussian convolutions approximate $\Phi_e$ together with its
first two derivatives, and their Taylor polynomials give the required
polynomial approximations on $\overline B_2$.

The first two derivatives of $\varsigma$ are bounded on $\R^d$.
Since $\Phi_e\circ\varsigma=\Phi$, the chain rule gives
\[
  \|P_j\circ\varsigma-\Phi\|_{C^2(\R^d)}
  \le C\|P_j-\Phi_e\|_{C^2(\overline B_2)}
  \longrightarrow0.
\]
Finally, each coordinate of $\varsigma$ is a polynomial of degree
at most two divided by $\theta$. Choosing $\ell_j$ with
$\deg P_j\le\ell_j$ and taking a common denominator yields
$
  P_j\circ\varsigma=q_j/\theta^{\ell_j}$ and
  $
\deg q_j\le2\ell_j$. \qquad \qquad \qed
\end{proof}


\medskip
\noindent\textbf{Proof of Theorem~\ref{thm:completeness}.}
Fix $\gamma>\Lambda$ and let $w:=\theta^{2m-1}$. We first
construct a smooth gradient field with a strict weighted margin,
then preserve this margin under rational approximation.

Since $\cG\ba_c=-U_k$ by the definition of $\ba_c$ in Section~\ref{sec:SOS}, we set $\gamma_c:=1-\inf_{\R^d}U_k$. Then
$\gamma_c+U_k\ge1$. The leading homogeneous part of $U_k$ is
positive definite of degree $4m-2$, so the ratio
$(\gamma_c+U_k)/w$ is bounded away from zero at infinity and on
every compact set. Thus, for some $c_c>0$,
\begin{equation}\label{eq:anchor}
  \cG\ba_c\le\gamma_c-c_cw
  \qquad\text{on }\R^d.
\end{equation}

Choose $\eta\in(0,1)$ small enough that
$\gamma_\eta:=(1-\eta)\Lambda+\eta\gamma_c<\gamma$.
By Lemma~\ref{lem:cutoff}, the cutoff field
$\hat\ba_R=\nabla\psi_R$, with $\psi_R\in C_c^\infty(\R^d)$,
satisfies $\cG\hat\ba_R\le\Lambda+\kappa_Rw$ with $\kappa_R\to0$.
We then set $\ba_0:=(1-\eta)\hat\ba_R+\eta\ba_c$. By convexity
of $\cG$ and \eqref{eq:anchor},
\(
  \cG\ba_0
  \le \gamma_\eta-\bigl(\eta c_c-(1-\eta)\kappa_R\bigr)w.
\)
We fix $R$ large enough that $(1-\eta)\kappa_R\le\eta c_c/2$.
This gives
\begin{equation}\label{eq:interpolated-margin}
  \cG\ba_0\le\gamma_\eta-\frac{\eta c_c}{2}w.
\end{equation}

By Lemma~\ref{lem:rational-approx}, choose
$\Phi_j=q_j/\theta^{\ell_j}$ with $\deg q_j\le2\ell_j$ and
$\Phi_j\to\psi_R$ in $C^2(\R^d)$. Let
\[
  \ba_j:=(1-\eta)\nabla\Phi_j+\eta\ba_c,\qquad
  \mathbf e_j:=\ba_j-\ba_0.
\]
Then $\|\mathbf e_j\|_\infty+
\|\operatorname{div}\mathbf e_j\|_\infty\to0$. Since $R$ is fixed
and $\hat\ba_R$ has compact support, we have
$|\nabla V-2\ba_0|=(1-\eta)|\nabla V-2\hat\ba_R|\le Cw$
for some $C$ independent of $j$. Expanding $\cG$ and using
$w\ge1$ gives
\[
  \cG\ba_j-\cG\ba_0
  \le w\left(
    \|\operatorname{div}\mathbf e_j\|_\infty
    +\frac{C}{\varepsilon}\|\mathbf e_j\|_\infty
    +\frac{1}{\varepsilon}\|\mathbf e_j\|_\infty^2
  \right).
\]
For $j$ sufficiently large, the quantity in parentheses is at
most $\eta c_c/4$. It follows from
\eqref{eq:interpolated-margin} that
\(
  \cG\ba_j\le\gamma-\frac{\eta c_c}{4}w.
\) For this $j$, let $p:=(1-\eta)q_j+\frac{\eta}{2}\theta^{\ell_j}V$.
Then $\deg p\le2\ell_j+2m$, and
\(
  \ba_j
  =\nabla\left(\frac{p}{\theta^{\ell_j}}\right)
  =\frac{\mathbf b}{\theta^\ell},
  \
  \ell:=\ell_j+1,\
  \mathbf b:=\theta\nabla p-\ell_j p\nabla\theta.
\)
Hence $\deg\mathbf b\le2\ell+2m-1$, and \eqref{eq:curl} holds
because $\ba_j$ is a gradient. This proves the claim with $c=\eta c_c/4$. \qed

\medskip
\noindent \textbf{Proof of Theorem~\ref{thm:convergence}.\,}
By Lemma~\ref{lem:monotone} and Proposition~\ref{prop:certificate}, the sequence $(\Lambda_\ell)_{\ell\in\N}$ is nonincreasing and bounded from below by $\Lambda$, so that it converges to some limit $\Lambda_\infty\ge\Lambda$. It remains to show that $\Lambda_\infty\le\gamma$ for every $\gamma>\Lambda$.

Fix $\gamma>\Lambda$, and let $\ell$, $\bb$ and $c$ be as in Theorem~\ref{thm:completeness}. Multiplying \eqref{eq:completeness-margin} by $\theta^{2\ell}$ and using \eqref{eq:Pi}, we obtain
$\Pi_\ell(\gamma,\bb)\ge c\,\theta^{2\ell+2m-1}$  on $ R^d$ .
We check the two hypotheses of Proposition~\ref{thm:reznick}. First, $\Pi_\ell(\gamma,\bb)\ge c>0$ on $\R^d$, since $\theta\ge1$. Second, since $\deg\bb\le2\ell+2m-1$, every term in \eqref{eq:Pi} has degree at most $D\coloneqq4\ell+4m-2$, and the lower bound $c\,\theta^{D/2}$ has exactly this degree. Evaluating along rays $x=t\omega$ with $|\omega|=1$ and letting $t\to\infty$ shows that the homogeneous part of degree $D$ of $\Pi_\ell(\gamma,\bb)$ is bounded from below by $c|x|^D$. In particular, it is the leading homogeneous part, it has even degree, and it is positive definite. Proposition~\ref{thm:reznick} thus yields $N\in\N$ with $\theta^N\Pi_\ell(\gamma,\bb)\in\Sigma[x]$, and by 
Proposition \ref{lem:lift}, we obtain  $\theta^N\widehat\Pi_\ell(\gamma,\bb)\in\Sigma[x,y,z]$. 
Since $\bb$ also satisfies the degree bound and \eqref{eq:curl}, the pair $(\gamma,\bb)$ is feasible in \eqref{eq:hierarchy}, so that $\Lambda_{\ell,N}\le\gamma$. By Lemma~\ref{lem:monotone}, we conclude that $\Lambda_L=\Lambda_{L,L}\le\Lambda_{\ell,N}\le\gamma$ for all $L\ge\max\{\ell,N\}$, and hence $\Lambda_\infty\le\gamma$.
\qed
\vspace{-0.5cm}
\section{Additions to Section \ref{sec:IS}}\label{app:sec6}

We have seen that plain Monte Carlo fails because the paths that dominate $z_T$ (those with $A_T \approx \xi_k$) are exponentially rare under the original dynamics. 
Even worse, the typical weights are all similar, so the sample variance is small and
the error bars look tight. Nothing in the sample indicates that the important
paths are missing. Even sampling the rare paths is not enough by the following remark.

\begin{remark}[Cost of plain Monte Carlo]\label{rem:MC}
For $k\neq0$, achieving a fixed relative accuracy \eqref{ss} by plain Monte Carlo requires a number of samples growing exponentially in $T$ at rate
$\Lambda(2k)-2\Lambda(k)$, whereas observing the dominant paths requires
a growth rate of $I(\xi_k)$. Evaluating the supremum in
\eqref{eq:varadhan} for $\Lambda(2k)$ at $\xi_k$ gives
\[
  \Lambda(2k)-2\Lambda(k)
  \ge 2k\xi_k-I(\xi_k)-2\Lambda(k)
  = I(\xi_k).
\]
Thus, estimating the exponential moment with a fixed relative
accuracy is at least as demanding as observing the dominant paths.
\hfill $\diamond$
\end{remark}

\noindent \textbf{Proof of Proposition~\ref{prop:girsanov}.}
Since $X^\ba$ is nonexplosive, $Z$ is a positive local martingale under
$\P^\ba_x$. By Ruf's criterion~\cite{Ruf2015}, it is a true martingale, so that
$\E^\ba_x[Z_T^{\ba}]=1$, if the SDE with the drift shifted by the Girsanov term does
not explode. This drift is $(-\nabla V+2\ba)-2\ba=-\nabla V$, so the condition
is nonexplosion of \eqref{eq:sde}, which holds by
Proposition~\ref{prop:global_solvability}. The assertion then follows from
Girsanov's theorem~\cite[Sec.~8.6]{Oksendal}. \qed

\begin{lemma}\label{lem:admissible}
Let $\ba=\nabla\psi\in C^1(\R^d;\R^d)$ be a gradient field, and suppose that there exists a field $\bg\in C^1(\R^d\setminus\{0\};\R^d)$, homogeneous of degree $2m-1$, such that
\[
\ba-\bg=O(|x|^{2m-2}),\qquad \nabla(\ba-\bg)=O(|x|^{2m-3}),\qquad \dvg\ba=O(|x|^{2m-2})\qquad\text{as }|x|\to\infty .
\]
Let $\psi_{2m}(x)\coloneqq\frac1{2m}\,x\cdot\bg(x)$. If
$
W\coloneqq V_{2m}-2\psi_{2m}$ is positive definite,
then $\ba$ is admissible, with any $\alpha\in(0,1)$ sufficiently close to $1$.
\end{lemma}
\begin{proof}
The field $\operatorname{curl}\bg$ is homogeneous of degree $2m-2$ and equals $-\operatorname{curl}(\ba-\bg)=O(|x|^{2m-3})$, so $\operatorname{curl}\bg=0$. By Euler's identity, $\partial_i(x\cdot\bg)=g_i+\sum_jx_j\partial_jg_i=2m\,g_i$, i.e., $\nabla\psi_{2m}=\bg$, and $\psi_{2m}$ is homogeneous of degree $2m$. Integrating $\nabla(\psi-\psi_{2m})=\ba-\bg$ along the ray from $x/|x|$ to $x$ gives $\psi=\psi_{2m}+O(|x|^{2m-1})$, so that $V^\ba=V-2\psi=W+O(|x|^{2m-1})\to+\infty$ by positive definiteness of $W$.

Since $W$ is homogeneous of degree $2m$, $x\cdot\nabla W=2mW>0$ for $x\neq0$, so $\nabla W$ does not vanish on the unit sphere and $|\nabla W|\ge c|x|^{2m-1}$. As $\nabla V^\ba=\nabla W+O(|x|^{2m-2})$, we obtain $|\nabla V^\ba|\ge c|x|^{2m-1}-C(1+|x|^{2m-2})$, whereas $\Delta V^\ba=\Delta V-2\dvg\ba=O(|x|^{2m-2})$. This gives the first condition in \eqref{eq:admissibility} for every $\alpha\in(0,1)$.

For the second condition, $h=e^{\psi/\varepsilon}$ gives
\[
h^{-2}e^{-\alpha V^\ba/\varepsilon}=\exp\Big(-\frac1\varepsilon\big(\alpha V+2(1-\alpha)\psi\big)\Big).
\]
Since $2\psi_{2m}=V_{2m}-W$, the homogeneous part of degree $2m$ of $\alpha V+2(1-\alpha)\psi$ is $V_{2m}-(1-\alpha)W$, which is positive definite for $\alpha$ close to $1$, because $V_{2m}$ is. Hence $\alpha V+2(1-\alpha)\psi$ is bounded from below, and the right-hand side is bounded.
\qed\end{proof}
\vspace{-3mm}
\begin{remark}\label{rem:admissible-fields}
For a rational gradient field $\ba=\bb/\theta^\ell$ with $\deg\bb\le2\ell+2m-1$,
the assumptions of Lemma~\ref{lem:admissible} hold with
$\bg=\bb_{2\ell+2m-1}/|x|^{2\ell}$, where $\bb_{2\ell+2m-1}$ is the homogeneous
part of $\bb$ of degree $2\ell+2m-1$. If $\deg\bb\le2\ell+2m-2$, then $\bg=0$
and $W=V_{2m}$, so every such field is admissible. For separable fields with
$a_i(x_i)=c_ix_i^{2m-1}+O(|x_i|^{2m-2})$ and $V_{2m}=\sum_i\alpha_ix_i^{2m}$,
positive definiteness of $W$ reads $c_i<m\,\alpha_i$. \hfill $\diamond$
\end{remark}
\end{document}